\documentclass{article}
\usepackage[utf8]{inputenc}
\usepackage{amsmath}
\usepackage{amsfonts}
\usepackage[inner=23 mm, outer=23 mm, top= 25 mm, bottom= 25 mm]{geometry}
\usepackage{amssymb}
\usepackage{mathtools}
\usepackage{amsthm}
\newtheorem{example}{Example}
\usepackage{shuffle}
\usepackage{hyperref}
\usepackage{tikz-cd}
\usepackage{comment}
\usepackage{bbm}
\usepackage[
backend=biber,
style=numeric,
sorting=nyt, maxbibnames=99
]{biblatex}
\title{Towards a Marcinkiewicz Theorem for Expected Signatures}
\author{Ilya Chevyrev\textsuperscript{1}, Peter K. Friz\textsuperscript{2,3}, Matteo Ravot Licheri\textsuperscript{2}\\[0.6em]\small\textsuperscript{1}Scuola Internazionale Superiore di Studi Avanzati (SISSA), Trieste \\\small\textsuperscript{2}Technische Universität Berlin\\\small\textsuperscript{3}Weierstrass Institute for Applied Analysis and Stochastics, Berlin}

\date{}

\numberwithin{equation}{section}

\newcommand{\vs}{\vspace{0,5 cm}}

\newtheorem{theorem}{Theorem}[section]
\newtheorem*{theorem*}{Theorem}
\newtheorem{conjecture}{Conjecture}
\newtheorem{lemma}[theorem]{Lemma}
\newtheorem{corollary}[theorem]{Corollary}
\theoremstyle{remark}
\newtheorem*{remark}{Remark}
\theoremstyle{definition}
\newtheorem{definition}[theorem]{Definition}

\newcommand{\R}{\mathbb{R}}
\newcommand{\C}{\mathbb{C}}

\newcommand{\N}{\mathbb{N}}

\newcommand{\set}[2]{\lbrace #1|#2\rbrace}
\newcommand{\diffeq}[1]{\left\lbrace\begin{matrix}#1\end{matrix}\right.}

\newcommand{\sprod}[2]{\langle #1 ,#2 \rangle}

\newcommand{\norm}[1]{\Vert #1\Vert}

\newcommand{\E}[1]{\mathbb{E}[#1]}

\newcommand{\mf}[1]{\mathfrak{#1}}

\newcommand{\Tr}{\operatorname{Tr}}
\newcommand{\Ran}{\operatorname{Ran}}

\begin{document}
\maketitle

\begin{abstract}
Let $V$ be a finite-dimensional real vector space and let $X$ be a random variable on the tensor series algebra $T((V))$ taking values in the grouplike elements having polynomial cumulants, i.e. $\log_\otimes\E{X}\in T(V)$. We conjecture that $\log_\otimes\E{X}\in L(V)+ L(V)L(V)$ necessarily and develop proof techniques to obtain partial affirmative results for the conjecture. We make use of the structural richness of $T((V))$ to obtain three different partial results, showcasing different techniques and different structural aspects, drawing in different measures from the algebraic, the analytic and the probabilistic.\end{abstract} 

\vs

\setcounter{tocdepth}{2}
\tableofcontents

\section{Introduction}
\label{sec:intro}

 In 1939, Marcinkiewicz \cite{Marcinkiewicz_1939}, proved a remarkable property of the law of Gauss: it is the only nondegenerate probability measure on the real numbers with polynomial cumulants. That is, there exists no probability measure on the real line  whose cumulant-generating function is a polynomial of degree $>2$.
 
 \begin{theorem}[Marcinkiewicz,  \cite{Marcinkiewicz_1939} Th\'eor\`eme 2]\label{MT original}
    Let $p:\C\longrightarrow \C$ be a polynomial function with $\deg p>2$. Then $\varphi=e^p$ cannot be the characteristic function of a probability measure.
\end{theorem}
 
 This striking result paved the way to foundational studies on the properties of cumulants and the use of characteristic function-adjacent methods in probability and statistics (notably \cite{Lukacs_Article} and \cite{CHF_Lukacs}). We remark that Baumann and Hegerfeldt generalized this theorem in the context of non-commutative probability in \cite{Baumann1985}.

 \vs

 From another perspective, the Lévy-Khintchine theorem (\cite{Klenke} for a modern exposition, the ideas go back to \cite{deFinetti1929} and \cite{ASNSP_1934_2_3_3-4_337_0}) characterizes (possibly degenerate) Gaussian measures as being exactly those arising as distributions of a continuous Lévy process at a certain fixed time, establishing a link between Lévy processes and the infinitely divisible measures introduced by de Finetti.

 \vs

 More recently, the rich theory of rough paths, first introduced in \cite{Lyons1998}, opened the possibility of studying a stochastic process through its stack of iterated (stochastic) integrals, also known as the signature, which is a decidedly more combinatorial object than the original process. When the rough path lift of a stochastic process is distributed on weakly-geometric paths (i.e. the chain rule is satisfied, such as with Stratonovich integration for semimartingales), knowledge of the signature at a specific time $T$ determines the paths up to tree-like equivalence on the interval $[0,T]$, see \cite{BoedihardjoGengLyonsYang2016}, which builds on \cite{HamblyLyons2010}.
 See also \cite{BC19} for an analogue of this result for non-geometric (branched) rough paths.

 \vs

We now link random signatures with moments of random variables.
First, suppose that $Y$ is a $V$-valued random variable.
Then the signature on the interval $[0,1]$ of the geometric process $Y_t=Yt$ is equal to $S_Y=\sum_{n=0}^\infty \frac{1}{n!}Y^{\otimes n}=\exp_\otimes(Y) \in T((V))$ (the space of tensor series). It is apparent that $\E{S_Y}$ is the sequence of moments of $Y$, weighted by $\frac{1}{n!}$, hence exactly the Taylor coefficients of the moment-generating function (MGF) of $Y$.
Another way in which random signatures play the role of moments comes from \cite{IlyaLyons}, in which the following was shown: 
suppose $S$ is a random grouplike element in $E(V)$ (the uniform  completion of $T(V)$, which we recall in Section \ref{sec:tensor}), such as the signature of a continuous semimartingale.
Suppose moreover that the expectation $\E{S}$ exists and lies in $E(V)$.
Then $\E{S}$ is sufficient to determine the distribution of $S$ on the grouplike elements, see Theorem \ref{Moment Problem} (see again \cite{BC19} for an extension to a non-geometric setting).
These observations naturally lead us to the following claim:

 \begin{equation*}
 \textbf{Expectations of grouplike-valued random variables in $E(V)$ generalize MGFs.}    
 \end{equation*}

 \vs
     
 From here it becomes evident that so-called signature cumulant $\log_\otimes\E{X}$ of a grouplike-valued random variable is an interesting and combinatorially rich object.
 These signature cumulants were first systematically studied in \cite{BO20} from a combinatorial perspective.
 Moreover,
 confirmed by the success of studying the Lévy-Khintchine formula for rough paths in \cite{FrizShekhar},
 the study of cumulants of signatures of semimartingales was thoroughly conducted in \cite{FHT-1} and subsequently \cite{FHT-2}, while the implication of determinism due to cumulants in $L(V)$ was studied in \cite{FSL}. Observing that continuous (time-homogenous) L\'evy diffusions are exactly the processes whose signature cumulants are polynomial of degree $\leq 2$ in the Lie components (which we later introduce as $\deg_{PBW}$), a subset of the authors formulated the following conjecture to extend Marcinkiewicz's Theorem \ref{MT original} to the noncommutative tensor setting:

\begin{conjecture}\label{conjecture}
    Let $A\in T(V)$. If there exists  a $G(V)$-valued random variable $X$  such that $A=\log_\otimes\E{X}$, then $A\in L(V)+ L(V)L(V)$.\footnote{Whenever $W$ is contained in some algebra, we use the notation $W+WW=
\left\{
w+\sum_{i=1}^{n}u_iv_i:
w,u_i,v_i\in W
\right\}$. Here we view $L(V)$ as subset of $(T(V),+,\otimes)$.
 }
\end{conjecture}

 \vs

 In this paper we give a partial positive answer to the conjecture and study the deeper interplay of algebraic, probabilistic and combinatorical structure, as well as display three different non-overlapping approaches to the problem, each relying on a different bit of the very rich structure of $T((V))$. 

 \vs

 We begin by delineating the setting of the problem and introducing the needed algebraic machinery in Section \ref{Setting}. The goal is to understand structurally why the degree in Lie components is relevant in Conjecture \ref{conjecture}, and not the tensor degree. It turns out that, when leveraging the fact that $T(V)$ is isomorphic (by the PBW theorem, as in \cite{HilgertNeeb} and \cite{Reutenauer}) to $S(L(V))$ as coalgebras (but not algebras!), the degree in Lie components is exactly the degree under a PBW isomorphism in $S(L(V))$, which furthermore corresponds to the degree as a differential operator on $G(V)$, if we interpret the elements of $T(V)\simeq \mf{U}L(V)$ as left-invariant differential operators on the grouplike elements $G(V)=\exp_\otimes(L((V)))$. Particular care is given to the very useful natural map known as the Eulerian idempotent (\cite{BSMF_1991__119_2_173_0}, \cite{grinberg2020hopfalgebrascombinatorics}), which provides a very convenient way of separating the components of elements in $T(V)$ by Lie degree. Furthermore, Marcinkiewicz's Theorem \ref{MT original} is reinterpreted in the language of commutative Hopf algebras (as observed already in \cite{FSL}).

 \vs

 In Section \ref{PBW} we prove our first generalization of Theorem \ref{MT original}. Leveraging the algebraic structure, we relate the expectation $\E{X}$ of a suitable grouplike-valued random variable $X$ to its noncommutative Fourier transform on $G(V)$, and consistently transform it through the Poincar\'e-Birkhoff-Witt desymmetrization isomorphism $\Xi$  induced by the Eulerian idempotent to the commutative Fourier transform of the random variable $\log_\otimes X$, which, through the truncations $T((V))\longrightarrow T^{(k)}(V)$ can be understood as a characteristic function. When the combinatorical relations are favourable, we can then use Marcinkiewicz theorem in its commutative Hopf-algebraic formulation to prove the following theorem:

 \begin{theorem}[PBW-Method]\label{thm:PBW_method}
      Let $\E{X}=\exp_\otimes(A)$, $A\in T(V)$ and $\mf{U}$ be the functor giving the universal enveloping algebra of a Lie algebra. Let us suppose that there exists a surjective Lie algebra morphism  $\pi:L(V)\longrightarrow \mathcal{L}$ onto a finite-dimensional Lie algebra $\mathcal{L}$ such that the following conditions are met:
      
      \begin{enumerate}
          \item \begin{equation*}
              \deg_{PBW}A=\deg_{PBW} \mf{U}\pi(A)
          \end{equation*}

          \item There exists a Lie subalgebra $\mathcal{A}\subseteq L(V)$ such that $A\in\mf{U}\mathcal{A}$ and $\pi(\mathcal{A})$ is abelian in $\mathcal{L}$.
      \end{enumerate}
      
      Then $\deg_{S(L(V))} \Xi[L(V)]A\leq 2$. 
\end{theorem}

      \vs

      It is easy to see that this theorem specializes to the classical Marcinkiewicz theorem whenever the projection goes to an abelian Lie algebra $\mathcal{L}$. This theorem implies, for example, that polynomials of the form $\sum_{k=1}^np_k(L_k)$ cannot be signature cumulants,
      where \(L_1,\ldots,L_n\in L(V)\) freely generate a Lie subalgebra and $p_1,\dots,p_n$ are real polynomials of one variable such that at least one $p_i$ has degree $>2$ (Example \ref{polynomial sum example}).

\vs

      In Section \ref{weighted-spectral-argument}, a spectral theoretic view is taken. Taking inspiration from the original proof in \cite{Marcinkiewicz_1939} and an elementary proof in \cite{Linnik1964}, we use unitary representations of $G(V)$ to apply spectral bounds to the expectations of the random operators obtained thus. Through this method we prove the conjecture to be correct when the highest-order term of $\log_\otimes\E{X}$ in Lie degree has a simple form as in the following theorem.

\vs

\begin{theorem}[WS-Method]\label{thm:WS_method}
Let $A\in T(V)$ be a real tensor polynomial.  Suppose there are
positive weights $w$ such that its highest weighted component\footnote{Fix a basis $e_1,\ldots,e_d$ of $V$ and positive 
weights $w=(w_1,\ldots,w_d)$. The weighted degree of a tensor 
monomial $e_{i_1}\cdots e_{i_r}$ is defined as 
$w_{i_1}+\cdots+w_{i_r}$.} is
\[
                 A_D=cH^k,
\]
where $c\in\mathbb R\setminus\{0\}$, $k\geq3$ is an integer, and
$H\in L(V)\setminus\{0\}$ is a Lie polynomial.
Then there is no $G(V)$-valued random variable $X$ satisfying
\[
                   \log_\otimes\mathbb E[X]=A.
\]
\end{theorem}

\vs

This strategy deals with examples whose highest PBW-homogeneous term can be written in the desired form, and does not care about the rest of the tensor polynomial.
This implies that polynomials such as $e_1^2+e_2^2+[e_1,e_2]^4$ cannot arise as signature cumulants (Example \ref{example WS e_1^2+e_2^2+[e_1,e_2]^4}).

\vs

In Section \ref{Section: CLT} we rely again on the truncations $T((V))\longrightarrow T^{(k)}(V)$ to restrict the problem to a finite-dimensional one. Then, by judiciously applying the Central Limit Theorem for Nilpotent Lie Groups (originally in \cite{Wehn_1}, \cite{Wehn_2} and \cite{Wehn_PhD}, further developments in \cite{breuillardCLT}. See also \cite{breuillardRW}) along with well-chosen quotients of $T^{(k)}(V)$, we are able to deduce the following condition on the lowest (weighted-)tensor-degree term of $\log_\otimes\E{X}$:

\begin{theorem}[CLT-Method]\label{thm:CLT_method}
        Let $A\in T(V)$ be such that there exists a grouplike-valued random variable $X$ satisfying $\log_\otimes\E{X}=A$. Let $e_1\dots, e_d$ be a basis of $V$, $w\in (\N^*)^d$ be a weighting, $r\in \N$. Suppose that there exists a surjective graded Lie algebra map $
    \pi:L^{(r),w}(V)\longrightarrow \mathcal{L}$, where $\mathcal{L}$ is a graded finite-dimensional Lie algebra, such that each weighted dilation $\delta_\lambda^w$ induces a degree-preserving map $\tilde\delta^w_\lambda:\mathcal{L}\longrightarrow \mathcal{L}$. Let $P_r$ be the nonzero homogeneous component of $\mf{U}\pi A$ of the lowest degree with weight $w$ (in the sense that $\delta_\lambda^wP_r=\lambda^rP_r$).

    \vs
    
    Then it holds that $P_r\in \mathcal{L}+\mathcal{L}\mathcal{L}$. Furthermore, the quadratic component of $P_r$ is positive-semidefinite.  
\end{theorem}

\vs

This method gives control over the lowest-order (weighted) tensor-homogeneous component, implying, for example, that $A=e_1e_2[e_1,e_2]^2+[e_1,[e_1,e_2]]^2$ cannot be a signature cumulant (Example \ref{example CLT homogeneous}). Along the way, we use the moment method of the paper \cite{IlyaLyons} to prove a Central Limit Theorem for weakly-geometric signatures (Corollary \ref{Central Limit Theorem for Signatures}), showing that the signature of Brownian motion plays in the context of grouplike-valued random variables a role akin to a normally distributed random variable in the classical setting.
It is interesting to remark that Theorem \ref{thm:CLT_method} provides conditions on the lowest components of signature cumulants while Theorem \ref{thm:WS_method} provides conditions on the highest.

\vs

The paper concludes with a series of examples in Section \ref{Examples}.

\vs

\textbf{Acknowledgements}: The authors acknowledge funding by the Deutsche
Forschungsgemeinschaft (DFG, German Research Foundation) – CRC/TRR 388
``Rough Analysis, Stochastic Dynamics and Related Fields'' – Project ID
516748464.
I.C. acknowledges support from the European Research Council (ERC) via the Starting Grant SQGT 101116964.

\vs

For the purpose of open access, the authors have applied a CC BY public copyright licence to any author accepted manuscript arising from this submission.

\vs

\textbf{AI disclaimer}:  AI was not used to establish the writing, formulating and synthesizing of the paper, nor to cook-up the definitions, statements or proofs. 
The authors acknowledge that AI was useful in helping find relevant literature across many different fields, gaining better intuition, proofreading and other auxiliary roles.

\section{Setting and Motivation}\label{Setting}

\subsection{The Tensor Series Algebra}
\label{sec:tensor}

All associative algebras in this paper, unless explicitly stated otherwise, are supposed to be unital and algebra morphisms preserve the unit.

\vs

Let $V$ be a real $d$-dimensional vector space. The free way of turning it into an algebra is to consider the tensor algebra $T(V)\simeq \bigoplus_{k=0}^{\infty}V^{\otimes k}$, with the concatenation product (in other words, we are evaluating $V$ in the left-adjoint to the forgetful functor $\R-\texttt{AssocAlg}\longrightarrow \R-\texttt{Mod}$). Other than the product, it also has a natural coproduct which is the unique algebra morphism $T(V)\longrightarrow T(V)\otimes T(V)$ extending $v\longrightarrow 1\otimes v+v\otimes 1$ for elements in $V$. Together with the counit $\varepsilon$ being the projection $T(V)\longrightarrow V^{\otimes 0}\simeq \R$ and the unit $\eta:\R\longrightarrow T(V)$ such that $\varepsilon\circ\eta=\texttt{id}_\R$, $T(V)$ is a bialgebra. It admits an antipode $S:T(V)\longrightarrow T(V)$ defined from $S(v_1\dots v_k)=(-1)^kv_k\dots v_1$, where each $v_j\in V$.

\vs

Beside the natural grading given by the tensor degree, there is another grading on the vector space underlying $T(V)$. To see this, let $L(V)$ be the free Lie algebra over $V$, $\mf{U}$ the universal enveloping algebra functor and let $A$ be a real associative algebra. Then, by the universal properties in play, it holds

\vs

\begin{equation}
    \texttt{Hom}_{\R-\texttt{Alg}}(T(V),A)\simeq \texttt{Hom}_{\R-\texttt{Mod}}(V,A)\simeq \texttt{Hom}_{\R-\texttt{LieAlg}}(L(V),A)\simeq \texttt{Hom}_{\R-\texttt{Alg}}(\mf{U}L(V), A)
\end{equation}

\vs

therefore, by the Yoneda Lemma:

\begin{equation}
    T(V)\simeq \mf{U}L(V)
\end{equation}

\vs

Seeing that $T(V)$ can be identified with the universal enveloping algebra of $L(V)$ and that $\R$ is a field of characteristic $0$, Poincaré–Birkhoff–Witt theorem (a standard treatment is found in \cite{HilgertNeeb} theorem 7.1.9, but also \cite{Quillen} in Appendix B.3 and theorem 0.2 in \cite{Reutenauer}) provides that $T(V)$ is canonically isomorphic as a coalgebra to $SL(V)$, the free commutative algebra over the vector space $L(V)$. The grading that $SL(V)$ induces on $T(V)$ is what we will refer from now on as the Lie grading, PBW grading or the differential grading (more on this in Definition \ref{PBW degree}). It is important to mention that it is not compatible with the concatenation product.

\vs

The truncated tensor algebras $T^{(k)}(V)$ are given by the quotient $T(V)/\bigoplus_{j=k+1}^\infty V^{\otimes j}$. We denote the canonical projections $\pi_k$. It is worth noticing that $T^{(k)}(V)$ is the free step-$k$ nilpotent associative $\R$-algebra of $V$, so it still arises from the left-adjoint to a forgetful functor. Moreover, although it is not a Hopf algebra, it is still a coalgebra algebra object in the category of unital associative augmented algebras with step-$k$ nilpotent augmentation ideal.

\vs

From here we can define the tensor series algebra $T((V))\simeq \lim\limits_{\longleftarrow}T^{(k)}(V)$. The underlying vector space thereof is $\prod_{k=0}^\infty V^{\otimes k}$. The primitive elements of $T((V))$ consist of the Lie series algebra $L((V))$ and the grouplike elements $G(V)$ form the free pro-nilpotent group $\lim\limits_{\longleftarrow}\mf{G}T^{(k)}(V)$. We equip $T((V))$ with the initial topology generated by all the canonical projections into the $T^{(k)}(V)$'s (which we will still call $\pi_k$ with a slight abuse of notation).

\vs

 $T((V))$ comes equipped with a family of dilation operators (which descends to $T^{(k)}(V)$ for every $k$) from its universal property:
\begin{equation}\label{dilations on T((V))}
    \begin{tikzcd}
    V\arrow[r]\arrow[dr,"v\rightarrow \lambda v"']& T((V))\arrow[d,"\delta_\lambda"]\\
    & T((V))
\end{tikzcd}
\end{equation}

\vs

Topologically, we put on $T(V)$ the locally convex topology that satisfies the following mapping property in the category of $m$-convex algebras (as used in \cite{IlyaLyons}):

\begin{equation}
    \texttt{Hom}_{\R-\texttt{Mod}}(V,A)\simeq \texttt{Hom}_{\texttt{m-ConvAlg}}(T(V),A), \hspace{0,5 cm} \forall A\in \tt{m-ConvAlg}
\end{equation}

\vs

It is strictly finer than the topology induced by any $\ell^p$ norm on $T(V)$ and makes the natural inclusion $T(V)\longrightarrow T((V))$ continuous, but not open, where $T((V))$ is endowed with the product topology.

\vs

Still following \cite{IlyaLyons}, we denote by $E(V)$ the uniform completion of $T(V)$:

\begin{definition}\label{E(V)}
    Let $V$ be a finite dimensional real vector space. Then $E(V)$ is defined as the uniform completion of $T(V)$. In other words, after embedding  $V\longrightarrow E(V)$ in the natural way, it satisfies the following universal property: for every continuous linear map $\varphi:V\longrightarrow A$, where $A$ is a complete locally m-convex algebra, there exists a unique map of topological algebras $\tilde{\varphi}:E(V)\longrightarrow A$ such that

    \begin{equation}
        \begin{tikzcd}
            V\arrow[r]\arrow[d,"\varphi"]& E(V)\arrow[dl,dotted,"\exists!\tilde{\varphi}"] \\ 
            A
        \end{tikzcd}
    \end{equation}
\end{definition}

\begin{remark}
    $E(V)$ embeds into the closure of $T(V)$ with respect to any $L^p$ norm.
\end{remark}

\vs

It is important to observe that, after embedding everything into $T((V))$ $$E(V)\neq \overline{T(V)}=T((V))$$

Truly, when seen as a subspace of $T((V))$, a characterization of $E(V)$ for any locally convex topological space $V$ comes from Corollary 2.5 in \cite{IlyaLyons}. We adapt it for the case where $V$ is a Banach space, as we work with finitely dimensional $V$:

\begin{lemma}
    Let $V$ be a finite dimensional Banach space. Then, denoting by $\norm{\cdot}^{\otimes k}$ the induced norm on the projective tensor product $V^{\hat{\otimes}k}$, it holds
    
    \begin{equation}
        E(V)=\lbrace x| x=(x_k)_{k\geq 0}\in T((V))\wedge (\forall n)(n\in\N\Rightarrow \sum_{k=0}^\infty n^k\norm{x_k}^{\otimes k}<+\infty)\rbrace
    \end{equation}
    \end{lemma}

\vs

The following lemma will also be useful:

\begin{theorem}\label{exponential existence completeness}
    Let $V$ be a Hausdorff complete m-convex algebra and let $v\in V$. Then $\exp(v)=\sum_{k=0}^\infty \frac{1}{k!}v^k$ exists as a well defined element of $V$.
\end{theorem}
\begin{proof}
    By definition of m-convexity, there exists a family $(p_i)_{i\in I}$ of submultiplicative seminorms on $V$ that generate its topology. Let $s_n=\sum_{k=0}^n \frac{1}{k!}v^k$. Let $U$ be a neighbourhood of the origin in $V$. Then there exist $p_1,\dots,p_m$ and $\varepsilon>0$ such that $\bigcap_{k=1}^mB_k(\varepsilon)\subseteq U$, where $B_k(\varepsilon)$ consists of the elements $x\in V$ such that $p_k(k)<\varepsilon$. 

    \vs

    Now we calculate:

    \begin{equation}
        p_i(s_{n}-s_{n+j})\leq\sum_{k=n+1}^{n+j}\frac{1}{k!}p_i(v)^k
    \end{equation}

    which goes to $0$ as $n$ goes to infinity. Therefore, by taking $n$ large enough, for any $i,j$ we have $s_{n+i}-s_{n+j}\in U$, which implies by the arbitrarity of $U$ that $s$ is a Cauchy sequence and engenders a Cauchy filter. By the completeness of $V$ we conclude that it has a limit, and by $V$ being $T_1$ this limit is unique. 
\end{proof}

An immediate corollary:

\begin{corollary}
    Let $A\in T(V)$. Then $\exp_\otimes(A)\in E(V)$.
\end{corollary}
\begin{proof}
    By definition of $E(V)$, it is locally m-convex and topologically complete. As $T((V))$ is Hausdorff for finite-dimensional $V$ and $E(V)$ is a subspace thereof, it is Hausdorff too. The statement then holds directly from $T(V)\subseteq E(V)$ and Theorem \ref{exponential existence completeness}. 
\end{proof}

\vs

\subsection{Some Results on Hopf Algebras}

 Although the tensor series algebra $T((V))$ is the main setting when studying signatures, numerous related Hopf algebras, or similar structures, such as the shuffle algebra, the symmetric algebra $S(V)$ and the truncated tensor algebras $T^{(k)}(V)$ also play a significant role. It is natural to present the algebraic background with a moderate amount of generality, clearing the structural relationships. The material treated here is standard and important references include \cite{Cartier}, \cite{Hopf_Cartier}, \cite{Reutenauer}, \cite{MilnorMoore}.

\vs

\begin{definition}[Hopf Algebra]
    Let $R$ be a ring. We recall that $H$ is a Hopf algebra over $R$ given a sextuplet $(H, \nabla, \Delta, \eta, \varepsilon, S)$ such that $(H, \nabla, \eta)$ is an algebra over $R$, $(H, \Delta, \varepsilon)$ is a coalgebra over $R$, the coproduct and counit are algebra morphisms for the algebra structure (hence $(H, \nabla, \Delta, \eta, \varepsilon)$ is a bialgebra) and $S:H\longrightarrow H$ is an $R$-linear map, called the antipode, such that $\nabla(S\otimes \texttt{id}_H)\Delta=\eta\circ\varepsilon=\nabla(\texttt{id}_H\otimes S)\Delta$.
\end{definition}

\vs

\noindent The information needed to make a bialgebra into a Hopf algebra is encoded in the commutativity of the following diagram:

\vs

\begin{equation}
\begin{tikzcd}\label{Hopf diagram}
    & H\otimes H\arrow[rr, "S\otimes \texttt{id}_H"] && H\otimes H\arrow[dr,"\nabla"]  \\ 
    H\arrow[ur, "\Delta"]\arrow[dr, "\Delta"']\arrow[rr,"\varepsilon"] && R\arrow[rr, "\eta"] && H \\
    & H\otimes H\arrow[rr, "S\otimes \texttt{id}_H"] && H\otimes H\arrow[ur,"\nabla"']  
\end{tikzcd}   
\end{equation}

\vs

\begin{remark}
We observe that not much is requested to make sense of the diagram \eqref{Hopf diagram} aside from it existing in a monoidal category. As such, given a monoidal category $\mathcal{C}$, we say that an object $H$ is a Hopf algebra object internal to $\mathcal{C}$ if and only if $H$ is a bialgebra internal to $\mathcal{C}$ and the \eqref{Hopf diagram} commutes.
\end{remark}

\vs

\begin{remark}
    In what follows we will always take $R$ to be one of the fields $\R$ or $\C$. In particular, both are of characteristic $0$.
\end{remark}

\vs

We denote by $\mathfrak{P}:\tt{Hopf\longrightarrow Lie-alg}$ the functor that associates to a Hopf algebra its Lie algebra of primitive elements (elements $L$ such that $\Delta L=1\otimes L+L\otimes 1$). Similarly, $\mathfrak{G}:\tt{Hopf}\longrightarrow \tt{Grp}$ gives the grouplike elements (elements $g$ such that $\Delta g=g\otimes g$).

\noindent We denote by $\mathfrak{U}:\tt{Lie-alg\longrightarrow Hopf}$ the left adjoint of $\mathfrak{P}$, which is just the universal enveloping algebra, and $\mathfrak{K}:\tt{Grp\longrightarrow Hopf}$ the left adjoint of $\mf{G}$, which is the group-algebra functor over our preferred field of characteristic $0$.

\vs

Over fields of characteristic $0$ universal enveloping algebras behave particularly well, and are a very relevant class of Hopf algebras, as seen in the celebrated theorem of Milnor and Moore (\cite{MilnorMoore}):

\begin{theorem}[Milnor-Moore]\label{Milnor-Moore}
    Let $H$ be a Hopf algebra such that $\mf{P}H$ generates $H$ as an algebra (in particular, $H$ is cocommutative). Then $H$ is isomorphic to the universal enveloping algebra of the Lie algebra of its primitive elements:

    \begin{equation}
        H\simeq \mf{U}\mf{P}H
    \end{equation}
\end{theorem}

\vs

A dual theorem (in the sense that it involves the coalgebra structure) is due to Cartier, as seen in these notes \cite{Cartier}:

\begin{theorem}
    If $\mathbb{K}$ is a field of characteristic $0$ and $H$ is a cocommutative and conilpotent Hopf algebra, then $H\simeq \mathfrak{UP}H$. 
\end{theorem}

\vs

With this we already see many interesting facts about the Hopf algebras that are of interest to us, such as $T(V)\simeq \mf{U}L(V)$, where $L(V)$ is the free Lie algebra over $V$, or $S(V)\simeq \mf{U}V_{ab}$, where $V_{ab}$ is the abelian Lie algebra with underlying vector space $V$.

\vs

\begin{example}\label{Example: Concatenation vs Shuffle}

The main examples most relevant to our setting are two different Hopf algebra structures on the same vector space $\oplus_{k=0}^\infty V^{\otimes k}$: one is the tensor algebra $(T(V),\otimes, \Delta_\shuffle)$, where the product is given by concatenation and the coproduct is the unique algebra morphism $T(V)\longrightarrow T(V)\otimes T(V)$ which sends $v\longrightarrow 1\otimes v+v\otimes 1$ $\forall v\in V$; and the shuffle algebra $(T(V),\shuffle,\Delta_{conc})$, which is obtained from the first through duality. 

\vs

The primitive elements of the tensor algebra $T(V)$ form the free Lie algebra $L(V)$, and, due to its cocommutativity, it holds $T(V)\simeq \mathfrak{U}L(V)$.
\end{example}

\vs

\begin{remark}
    While contextually clear, it is important to distinguish $\otimes$ when denoting the product on $T(V)$ from $\otimes$ when denoting the tensor product of two vector spaces. As such, we will usually denote the concatenation product of the tensor algebra by simply concatenating the terms.
\end{remark}

\vs

As products and coproducts can also be iterated, we will use the following convention on notation for the iterated product $\nabla^{(k)}:H^{\otimes k}\longrightarrow H$:

    $$\nabla^{(1)}=\texttt{id}_H$$
    $$\nabla^{(2)}=\nabla$$
    $$\nabla^{(k+1)}=\nabla^{(2)}(\texttt{id}_H\otimes\nabla^{(k)})$$

    \vs

    We define dually this kind of iteration for the coproduct $\Delta^{(k)}:H\longrightarrow H^{\otimes k}$:

    $$\Delta^{(1)}=\texttt{id}_H$$
     $$\Delta^{(2)}=\Delta$$
     $$\Delta^{(k+1)}=(\texttt{id}_H\otimes\Delta^{(k)})\Delta^{(2)}$$

     \vs
     
\subsubsection{Complete Hopf Algebras}

 To deal with signatures, however, a further step is needed. The correct object to look at is the tensor series algebra $T((V))$, with its exponentials and logarithms. Its deepest properties are captured by the structure of complete Hopf algebra. We remind here the most important facts about complete Hopf algebras, mostly following the foundational paper \cite{Quillen}.

 \vs

We recall that an augmented algebra $A$ is an algebra together with an algebra morphism $\varepsilon:A\longrightarrow \mathbb{K}$. We call $Ker(\varepsilon)$ the augmentation ideal of $A$. 

\vs

A filtered augmented algebra $A$ is an augmented algebra that has an decreasing filtration of bilateral ideals $F_0 A\supseteq F_1 A\supseteq\dots$ such that $1\in F_0A$ and $F_pA\cdot F_qA\subseteq F_{p+q}A$. The graded algebra associated to the filtered augmented algebra $A$ is $gr A=\bigoplus_{n=0}^{+\infty}F_nA/F_{n+1}A$. We say that $A$ is a complete augmented algebra if also the following conditions are met:

\begin{enumerate}
    \item $F_1A=Ker(\varepsilon)$
    \item $gr A$ is generated as an algebra by $gr_1A$
    \item $A=\lim\limits_{\leftarrow}A/F_nA$
\end{enumerate}

A property of complete augmented algebras is that they are quotients of rings of noncommutative power series, which are the objects with which we are working.

\vs

The forgetful functor from complete augmented algebras to augmented algebras has a very useful left adjoint, which we denote by $\mathfrak{C}$. Given an augmented algebra $B$ with augmentation ideal $\Bar{B}$, we set $F_nB=\Bar{B}^n$ and $\mathfrak{C}B=\lim\limits_{\leftarrow}B/\Bar{B}^n$. Therefore the tensor series algebra is the completion of the tensor algebra and everything fits nicely together. 

\vs

There is also a tensor product on complete augmented algebras, given by

\begin{equation}
    A\hat\otimes B=\mathfrak{C}(A\otimes B)
\end{equation}

It follows from the relevant universal properties that, in general, the following holds true:

\begin{equation}
    \mathfrak{C}A\hat\otimes\mathfrak{C}B=\mathfrak{C}(A\otimes B)
\end{equation}

\vs

A complete Hopf algebra $H$ is a complete augmented algebra with a cocommutative and coassociative coproduct $\Delta:H\longrightarrow H\hat\otimes H$ such that the augmentation $\varepsilon$ is the counit and the usual diagrams that relate the product, coproduct, unit, counit and antipode are commutative.

\vs

It is easy to see that the functor $\mathfrak{G}$ (resp. $\mathfrak{P}$) giving the grouplike (resp. primitive) elements of a complete Hopf algebra is the right adjoint to $\mathfrak{C}\mathfrak{K}$ (resp. $\mathfrak{C}\mathfrak{U}$). The exponential series establishes a well-defined bijection between the primitive and the grouplike elements of a complete Hopf algebra, whose inverse is given by the logarithmic series.

\vs
\vs

In this framework we have an adjunction between the tensor series algebra functor and the forgetful functor taking a complete Hopf algebra to the vector space of its primitive elements. Truly, it is easy to see:

\begin{equation}\label{Tensor-Primitive-adjunction}
    \texttt{Hom}_{\mathbb{K}-Mod}(V,\mathcal{P}H)\simeq \texttt{Hom}_{\texttt{CHopf}}(T((V)), H)
\end{equation}

\vs

\begin{example}
    The completion of the tensor algebra $T(V)$ yields the tensor series algebra $T((V))$, which is the natural setting for many disquisitions related to signatures and rough paths.
\end{example}

\vs

A general and in-depth treatment of complete Hopf algebras can be found in \cite{Quillen}.

\vs

\subsubsection{Duality}

As seen with Example \ref{Example: Concatenation vs Shuffle}, in the study of signatures of paths two different Hopf algebra structures on $T((V))$ are encountered: the tensor series algebra and the shuffle algebra. What is the relation between them? Here becomes apparent the fundamental concept of duality of Hopf algebras.

\vs

If $H$ is a finite dimensional vector space, then dualization yields the dual Hopf algebra $H^*=\texttt{Hom}(H,\mathbb{K})$, as finitely generated projective modules have the property $(H\otimes H)^*=H^*\otimes H^*$. In the case that $H$ is infinite dimensional, the canonical map $H^*\otimes H^*\longrightarrow (H\otimes H)^*$ is injective but in general it is not an isomorphism. Therefore, when dualizing an infinite-dimensional Hopf algebra $H$ one takes the reduced dual $H^\circ$ (some authors use the notation $\mathcal{R}(H)$) consisting of $\varphi\in H^*$ such that there exists a two-sided ideal $I\subseteq Ker\varphi$ of finite codimension. For a detailed discussion we cite \cite{Cartier}.

\vs

Let $\beta$ denote the bidual map $H\longrightarrow H^{\circ\circ}$, defined by $\beta(g)[\varphi]=\varphi(g)$. By definition

\begin{equation}
    \beta(g)[\varphi\psi]=(\varphi\otimes\psi)(\Delta g)
\end{equation}

\vs

Keeping in mind that all characters (functionals which are also algebra morphisms) are contained in the reduced dual, it is easy to see from here that

\begin{equation}
    g\in\mf{G}(H)\Leftrightarrow \beta(g)\in \texttt{Hom}_{\mathbb{K}-Alg}(H^\circ, \mathbb{K})\Leftrightarrow \beta(g)[\varphi\psi]=\beta(g)[\varphi]\beta(g)[\psi] \hspace{0,5 cm} \forall \varphi,\psi\in H^\circ
\end{equation}

This observation proves 

\begin{lemma}
    Let $H$ be a Hopf algebra. Then the grouplike elements of $H$ are naturally in bijection with the characters of the reduced dual algebra $H^\circ$.
\end{lemma}

\vs

\noindent Using the same approach, we obtain that primitive elements correspond to derivations in the unit element $1\in H$:

\begin{equation}
    l\in\mathfrak{P}(H)\Leftrightarrow \beta(l)(\varphi\psi)=\varphi(1)\beta(l)[\psi]+\beta(l)[\varphi]\psi(1) \hspace{0,5 cm} \forall \varphi,\psi\in H^\circ
\end{equation}

\vs

\subsection{Convolution and the Eulerian Idempotent}

Here is a brief introduction on the well-known topic of the convolution product of linear maps form a coalgebra to an algebra (see also \cite{Cartier}, \cite{Ebrahimi_Fard_2010}, \cite{grinberg2020hopfalgebrascombinatorics} for more use cases of the construction. See also \cite{TapiaBellingeri} for applications to branched rough paths). $(C,\Delta_C)$ be a coalgebra and let $(A,\nabla_A)$ be an algebra. Then the convolution product on $\texttt{Hom}_\R(C,A)$ is defined as follows:

\begin{equation}
    \varphi*\psi=\nabla_A\circ(\varphi\otimes\psi)\circ \Delta_C
\end{equation}

\vs

\begin{remark}
    Because convolution on $\texttt{Hom}(C,A)$ relies on both the coproduct of $C$ and the product of $A$, sometimes just denoting it as $*$ can be confusing. In these situations we write $*_C^A$, or even more explicitly $*_{\Delta_C}^{\nabla_A}$
\end{remark}

\vs

One of the fundamental properties of the convolution product is its relation with algebra and coalgebra morphisms (see also proposition 1.4.3 in \cite{grinberg2020hopfalgebrascombinatorics}):

\begin{lemma}
    Let $\alpha:A\longrightarrow A'$ be an algebra morphism and $\beta:C'\longrightarrow C$ be a coalgebra morphism. Furthermore, let $\varphi$ and $\psi$ be linear maps $C\longrightarrow A$. Then:

    \begin{enumerate}
        \item \begin{equation}
            \alpha\circ(\varphi*\psi)=(\alpha\circ\varphi)*(\alpha\circ\psi)\in \texttt{Hom}_\R(C,A')
        \end{equation}

        \item \begin{equation}
            (\varphi*\psi)\circ\beta=(\varphi\circ\beta)*(\psi\circ\beta)\in\texttt{Hom}_\R(C',A)
        \end{equation}
    \end{enumerate}
\end{lemma}
\begin{proof}
    The proof flows directly from the definitions:

    $$\alpha\circ(\varphi*\psi)=\alpha\circ\nabla_A\circ(\varphi\otimes\psi)\circ\Delta_C=\nabla_{A'}\circ(\alpha\otimes \alpha)\circ(\varphi\otimes\psi)\circ\Delta_C=(\alpha\circ\varphi)*(\alpha\circ\psi)$$

    \vs

    The second property is proved analogously:

     $$(\varphi*\psi)\circ\beta=\nabla_A\circ(\varphi\otimes\psi)\circ\Delta_C\circ\beta=\nabla_{A}\circ(\varphi\otimes\psi)\circ(\beta\otimes \beta)\circ\Delta_{C'}=(\varphi\circ\beta)*(\psi\circ\beta)$$
\end{proof}

\vs

The unit of the convolution algebra $(\texttt{Hom}_\R(C,A),*)$ is given by $\nu=\eta_A\circ\varepsilon_C$, the composition of the unit of $A$ with the counit of $C$.

\vs

As with every product on an unital algebra, so can exponentials and logarithms (and other analytic functions) be defined for the convolution algebra:

\begin{equation}
   \begin{matrix}
       \exp_*\varphi=\sum_{k=0}^\infty \frac{1}{k!}\varphi^{*k} \\ \\ \\
       \log_*\varphi=\sum_{k=1}^\infty \frac{(-1)^{k+1}}{k}(\varphi-\nu)^{*k}
   \end{matrix} 
\end{equation}
   \vs

   In the context of Hopf algebras, exponentials and logarithms relate to primitive elements in an interesting way:

   \begin{lemma}\label{coalgebra morphism-primitive}
       Let $C$ be a cocommutative coalgebra, $A$ be a Hopf algebra and let $\varphi:C\longrightarrow A$ be a linear map. Then:

       \begin{enumerate}
           \item if $\varphi$ takes values in the primitive elements of $A$ and $\exp_*\varphi$ exists, then $\exp_*\varphi$ is a coalgebra morphism

           \item if $\varphi$ is a coalgebra morphism and $\log_*\varphi$ exists, then $\log_*\varphi$ takes values in the primitive elements of $A$
       \end{enumerate}
   \end{lemma}
\begin{proof}
    \begin{enumerate}
        \item Let $\varphi$ be primitive-valued. Then $\Delta_A\varphi=1\otimes \varphi+\varphi\otimes 1$. As $A$ is a Hopf algebra, the coproduct $\Delta_A$ is an algebra morphism $A\longrightarrow A\otimes A$, therefore

        \begin{equation}\label{Delta*exponential}
            \Delta_A\exp_*\varphi=\exp_*(\Delta_A\varphi)=\exp_*(1\otimes\varphi+\varphi\otimes 1)
        \end{equation}

        \vs

        However, by letting $\tau_C:C\otimes C\longrightarrow C\otimes C$ be the transposition maps (that sends $c_1\otimes c_2$ to $c_2\otimes c_1$):
        
        \vs
        
        \begin{equation}
            (1\otimes\varphi)*(\varphi\otimes 1)=\nabla_{A\otimes A}((1\otimes\varphi)\otimes(\varphi\otimes 1))\Delta_C=\nabla_{A\otimes A}((\varphi\otimes 1)\otimes(1\otimes\varphi))\tau_C\Delta_C
        \end{equation}

    \vs

    As $C$ is cocommutative, $\tau\Delta_C=\Delta_C$, granting

    \begin{equation}
         (1\otimes\varphi)*(\varphi\otimes 1)=(\varphi\otimes 1)*(1\otimes\varphi)
    \end{equation}

    \vs

    Using this commutation the BCH-formula can be applied to equation \eqref{Delta*exponential} to conclude the proof:

    \begin{equation}
        \Delta_A\exp_*\varphi=\exp_*(1\otimes\varphi)*\exp_*(\varphi\otimes 1)=(1\otimes\exp_*\varphi)*(\exp_*\varphi\otimes 1)=(\exp_*\varphi\otimes \exp_*\varphi)\Delta_C
    \end{equation}
\vs

\item  The proof is similar, but in reverse:

\begin{equation}
    \Delta_A\log_*\varphi=\log_*(\Delta_A\varphi)=\log_*((\varphi\otimes \varphi)\Delta_C)=\log_*((1\otimes \varphi)*(\varphi\otimes 1))
\end{equation}

We have already seen above that $(1\otimes \varphi)$ and $(\varphi\otimes 1)$ commute with respect to the convolution product. Hence their convolutional logarithms also commute, which implies, still by an application of the BCH-formula:

\begin{equation}
    \Delta_A\log_*\varphi=\log_*(1\otimes \varphi)+\log_*(\varphi\otimes 1)=(1\otimes \log_*\varphi)+(\log_*\varphi\otimes 1)
\end{equation}
  \end{enumerate}
\end{proof}

\vs

The most important application of the convolutional logarithm is the Eulerian idempotent (\cite{BSMF_1991__119_2_173_0}, \cite{grinberg2020hopfalgebrascombinatorics}):

\begin{definition}\label{Eulerian Idempotent}
    Let $H$ be a cocommutative Hopf algebra. If it exists, the Eulerian idempotent of $H$ is defined as

    \begin{equation}
        E_1[H]=\log_{*_H^H}\texttt{id}_H
    \end{equation}

    Without further specification, in we will call $E_1[T((V))]$ the Eulerian idempotent and will denote it simply by $E_1$.
\end{definition}

\vs

Regarding questions of existence, the Eulerian idempotent exists in connected graded commutative and in connected graded cocommutative bialgebras, the most important examples for us being the symmetric (series) algebra and the completions of universal enveloping algebras (notably the tensor series algebra).

\vs

\begin{remark}
    If $V$ is a vector space, it is easily seen that the Eulerian idempotent $S(V)\longrightarrow V$ is defined simply by the canonical projection $\pi_1$. Truly, $\exp_*\pi_1=\texttt{id}_{S(V)}$.
\end{remark}

\vs

\vs

Convolution interacts in an interesting way with grouplike elements:

\begin{lemma}\label{grouplike linearization}
    Let $\Phi(x)=\sum_{k=0}^\infty \Phi_kx^k$ be a entire function and $\varphi\in \texttt{Hom}(C,A)$ such that $\Phi_*\varphi$ exists and let $g$ be a grouplike element of $C$. Then

    \begin{equation}
        \Phi_*\varphi(g)=\Phi(\varphi(g))
    \end{equation}
\end{lemma}
\begin{proof}
    The proof is a simple calculation:

    \begin{equation}
         \Phi_*\varphi(g)=\sum_{k=0}^\infty \Phi_k\nabla_A^{(k)}\varphi^{\otimes k}\Delta^{(k)}_Cg=\sum_{k=0}^\infty \Phi_k\nabla_A^{(k)}\varphi^{\otimes k}(g^{\otimes k})=\sum_{k=0}^\infty \Phi_k\varphi(g)^k=\Phi(\varphi(g))
    \end{equation}
\end{proof}

\vs

\subsection{Elements of Probability on Hopf Algebras}

For this section, let $H$ be a Hausdorff topological locally m-convex Hopf algebra (in the sense that it is a locally m-convex algebra and the counit, coproduct and antipode are continuous). 

\vs

As in \cite{IlyaLyons}, we use the Dunford integral to define expectations:

\begin{definition}
    Let $X$ be a random variable on $H$. We say that $X$ is integrable if there exists an element $\E{X}\in H$ such that

    \begin{equation}
        \E{\varphi(X)}=\varphi\E{X}, \hspace{0,5 cm} \forall \varphi\in H^*
    \end{equation}

    In this situation $\E{X}$ is called the expectation of $X$.
\end{definition}

\vs

In what follows, $X$ will be an integrable random variable on the grouplike elements $\mf{G}(H)$ of $H$ . We notice that

\begin{equation}
    \varepsilon(\E{X})=\E{\varepsilon(X)}=1
\end{equation}

\vs

\begin{remark}
    In the tensor series algebra $T((V))$, an element $x$ is invertible if and only if its evaluation $\varepsilon(x)$ through the counit $\varepsilon$ is invertible. Therefore, as $\varepsilon$ is linear, continuous and evaluates all grouplike elements to $1$, it is trivial to see, by the preceding equation, that $\E{X}$ is invertible whenever $X$ is a grouplike-valued random variable in $T((V))$. 
\end{remark}

\vs

\noindent Hence expectations of grouplike elements lie in the hyperplane $$1+\ker\varepsilon$$

\vs

\noindent Furthermore, the moments of $X$ are determined simply by it's expectation:

\begin{lemma}\label{Grouplike moments from expectation}
    Let $X$ be an integrable random variable on the group $\mathfrak{G}H$ of grouplike elements of some Hopf algebra $H$ where the Eulerian idempotent $E_1$ exists. Then the moments of $X$ and of $\log_\otimes X$ are linearly determined by $\E{X}$.
\end{lemma}
\begin{proof}
    The proof relies on Lemma \ref{grouplike linearization}. Indeed, $\E{X^k}=\E{\texttt{id}_H^{*k}X}=\E{\nabla^{(k)}\Delta^{(k)}X}=\nabla^{(k)}\Delta^{(k)}\E{X}$.

    As for the moments of $\log_\otimes X$, it follows

    $$\E{(\log_\otimes X)^{\otimes k}}=\E{(E_1X)^{\otimes k}}=E_1^{\otimes k}\Delta^{(k)}\E{X}$$

    \vs

    In the computation above $E_1=\log_* \texttt{id}_H$ is the Eulerian idempotent.
\end{proof}

\vs

The technique from the preceding lemma can be extrapolated further:

\begin{lemma}\label{grouplike linear functionals}
    Let $H$ be a m-locally convex Hopf algebra and $X$ a random variable on $\mf{G}(H)$. Let $(\varphi_k)_{1\leq k\leq n}$ be continuous linear functionals on $H$. Then

    \begin{equation}
        \E{\prod_{k=1}^n \varphi_k(X)}=\otimes_{k=1}^n\varphi_k\Delta^{(k)}\E{X}
    \end{equation}
\end{lemma}
\begin{proof}
    Let $\Phi:H^{\otimes n}\longrightarrow \R$ be the linear map corresponding to $\otimes_{k=1}^n\varphi_k$. Thus

    \begin{equation}
        \Phi(X^{\otimes n})=\prod_{k=1}^n \varphi_k(X)
    \end{equation}

    \vs

    $X$ being grouplike valued, it follows that $X^{\otimes n}=\Delta^{(n)}X$. Therefore

    \begin{equation}
        \E{\prod_{k=1}^n \varphi_k(X)}=\E{\Phi(X^{\otimes n})}=\Phi\Delta^{(n)}\E{X}
    \end{equation} 
\end{proof}

\vs

The ultimate goal of this paper is to characterize random variables $X\in G(V)$ and polynomials $P\in T(V)$ such that $\E{X}=\exp_\otimes(P)$.

\vs

\subsection{Moments lead to Hopf Algebras}

We want to understand structurally what does it mean for a random variable to have a moment. For starters, let $X$ be a random variable on a locally convex vector space $V$. Then the first moment of $X$, if it exists (i.e. is $X$ is integrable), is an element of $V$, and it is precisely the expectation $\E{X}$, which is the unique element of $V$ such that (in consistency with \cite{IlyaLyons}):

\begin{equation}
    L\E{X}=\E{L(X)} \hspace{0,5 cm} \forall L\in V^*
\end{equation}

\vs

Now, if $V=\R^d$, we say that the second moment of $X$, if it exists, is the collection of elements $\E{L(X)S(X)}$ for $L,S\in V^*$. In other words, by setting $\tt{diag}$ as the diagonal morphism $V\longrightarrow V\otimes V$, the second moment of $X$, if it exists, is the expectation of the pushforward $\texttt{diag}_*X\in V\otimes V$. 

\vs

The diagonal can be iterated so: let $\tt{diag}^{(k)}$ be the unique morphism $V\longrightarrow V^{\otimes k}$ that makes the following diagram commute for all $i\leq k$:

$$
\begin{tikzcd}
    V\arrow[r]\arrow[dr, "\texttt{id}_V"'] & V^k\arrow[r]\arrow[d, "pr_i"] & V^{\otimes k} \\
    & V
\end{tikzcd}
$$

We can thus define the moments of random variables (reformulating the definitions in \cite{Bogachev_2006}):

\begin{definition}
    Let $V$ be a complete locally convex vector space and let $X$ be a random variable on $V$. We say that $X$ posses a $k$-th moment for some $k\in \N$ if the the diagonal pushforward $\texttt{diag}^{(k)}_*X=X^{\otimes k}$ of $X$ to $V^{\otimes k}$ is integrable. If $V$ is infinitely dimensional, the tensor product is to be understood as the completion of the projective tensor product.

\vs

    In this case, the $k$-th moment of $X$ is precisely $\E{\texttt{diag}^{(k)}_*X}$
\end{definition}

\vs

By taking direct sums, we have canonical maps $\texttt{diag}^{(0)}\oplus\cdots\oplus\texttt{diag}^{(k)}:V\longrightarrow T^{(k)}V$. Hence this induces a map $\texttt{diag}^{(\infty)}:V\longrightarrow T((V))$ into the tensor series algebra of $V$, which is a complete Hopf algebra.

\begin{definition}
    We say that a random variable $X$ possesses all moments, if the random variable $\texttt{diag}^{(\infty)}(X)$ is integrable in $T((V))$.
\end{definition}

We notice that, up to rescaling $\texttt{diag}^{(k)}(X)$ be $\frac{1}{k!}$, the moments of $X$ are given by the expectation of $\exp_\otimes(X)$. Hence the definition above can be restated more elegantly.

\begin{definition}[Moments of Random Variables]
    We say that a random variable $X$ possesses a moment generating function, if the random variable $\exp_\otimes(X)$ is integrable in $T((V))$ and $\E{\exp_\otimes(X)}\in E(V)$.
\end{definition}

\vs

\begin{remark}
    Let $Y_t=tX$ be seen as a stochastic process. Then $\exp_\otimes (X)=\text{Sig}(Y)_1$ holds, meaning that the tensor exponential of $X$ corresponds to the signature at time $1$ of the path $Y_t$.
\end{remark}

\vs

\begin{remark}
    Let $V$ be finite dimensional. Then the existence of the $k$-th moment is equivalent to $X$ being $L^k$ and implies the existence of all moments of order lesser than $k$ by use of Hölder's inequality. This means that the definition of $k$-th moment can be restated as the integrability of $\exp_\otimes^{(k)}(X)$, where the exponential is taken in $T^{(k)}(V)$.
\end{remark}

\vs

\begin{remark}
    The definition of moments via tensor exponentials is closely linked to the definition via the moment generating function. Indeed, if $V$ is a finite dimensional vector space that we equip with a scalar product, then we can send $T(V)$ into $\mathcal{C}(K,\R)$, where $K$ is some compact neighbourhood of $0$ in $V$, via $x(\xi)=\sprod{x}{\texttt{diag}^{(k)}\xi}$ whenever $x\in T(V)$ is homogeneous of degree $k$. Hence in the image of this map lie polynomials. This extends to a map $\vartheta:E(V)\longrightarrow \mathcal{C}(K,\R)$, in whose image lie analytic functions. If the random variable $X$ has all moments, and furthermore $\E{\exp_\otimes(X)}\in E(V)$, then, for $\xi\in V$, it is apparent that 

    \begin{equation}
        \vartheta(\E{\exp_\otimes(X)})(\xi)=\E{e^{\sprod{X}{\xi}}}
    \end{equation}

    The map of $T(V)$ into $\mathcal{C}(K,\R)$ however factorizes through $S(V)$, so all noncommutative information is lost. 
\end{remark}

\vs

We can define the cumulants of random variables on the grouplike elements of $T((V))$:

\begin{definition}[Cumulants of Grouplike Elements]
    Let $X$ be an integrable random variable on $G(V)$. We call $\log_\otimes\E{X}$ the cumulant of $X$.
\end{definition}

\vs

Recall from Section \ref{sec:intro} that the expectations of grouplike-valued random variables generalises the notion of moments.
One of the reasons for this is the following solution of the  signature moment problem from \cite[Proposition~6.1]{IlyaLyons}:

\begin{theorem}\label{Moment Problem}
    Let $X,Y$ be $G(V)$-valued random variables such that $\E{X}=\E{Y}\in E(V)$, where $V$ is a finite-dimensional vector space. Then the probability distributions of $X$ and $Y$ coincide.
\end{theorem}

\vs

An interesting consequence of the preceding theorem is the following:

\begin{theorem}
    Let $X$ be a $G(V)$-valued random variable such that $A=\log_\otimes\E{X}\in L(V)+L(V)L(V)$ is positive-semidefinite in the quadratic component. Then $X$ is distributed as the signature of the Stratonovich lift of the Lévy diffusion on $L^{(\deg A)}(V)$ with generator $A$. 
\end{theorem}
\begin{proof}
    We move the diffusion to $L(V)$ through the canonical injection $L^{(\deg A)}(V)\longrightarrow L(V)$. By generalizations of Fawcett's formula as in \cite{FHT-1} and \cite{FHT-2}, it follows that $\E{SigB_1}=\exp_\otimes(A)$, where $B$ is the diffusion with generator $A$. Therefore $\E{X}=\E{SigB_1}$, and, by Theorem \ref{Moment Problem}, $X$ is distributed as $SigB_1$, the signature of $B$ at time $1$. 
\end{proof}

\vs

\subsection{Marcinkiewicz's Theorem on the Symmetric Hopf Algebra}

Let $V=\R^d$ and $\overline{S(V)}$ be the uniform completion of the symmetric algebra $S(V)$. Obviously, there is a natural projection $\pi:E(V)\longrightarrow \overline{S(V)}$. It is easy to see through the projection that $\exp:\mathfrak{P}\overline{S(V)}\longrightarrow \mf{G}\overline{S(V)}$ is a diffeomorphism from the primitive elements of $\overline{S(V)}$ to the grouplike elements of $\overline{S(V)}$. 

\vs

We will show that the classical Marcinkiewicz Theorem \ref{MT original} can be formulated in the setting of $\overline{S(V)}$ in a natural manner. First, however, we need to identify the primitive elements:

\vs

\begin{lemma}
    $\mf{P}\overline{S(V)}=\overline{S(V)}_1\simeq V$
\end{lemma}
\begin{proof}  
  Let $S^{(k)}(V)$ be the step-$k$ truncation of the symmetric algebra. It is a Hopf algebra object in the category of step-$k$ nilpotent commutative $\R$-algebras. As $S(V)$ is the universal enveloping algebra of $V$ when $V$ is regarded as an abelian Lie algebra, it is isomorphic to the Lie algebra of primitive elements of $S(V)$. As the coproduct respects the grading, it turns out that the primitive elements of $S^{(k)}(V)$ are also just the elements of $V$. 

  \vs

  Now let $X\in \overline{S(V)}$ be a primitive element. Then $\pi_k(X)$ is a primitive element in $S^{(k)}(V)$, therefore an element of $V$. As this holds true for every $k>0$, we conclude that $X\in V$ from the construction of $\overline{S(V)}$.

\end{proof}

\vs

\begin{remark}
    The preceding lemma has the implication that $\mf{G}\overline{S(V})$ is diffeomorphic (and isomorphic due to the BCH formula collapsing in the abelian case to additivity) to $V$. 
\end{remark}

\vs

We can reformulate Theorem \ref{MT original} in a Hopf-algebraic version:

\begin{theorem}\label{Symmetric Marcinkiewicz}
    Let $X$ be a random variable on $\mf{G}\overline{S(V)}$ and let $A=\log_\odot\E{X}\in S(V)$. Then $\deg A\leq 2$ and $A$ corresponds to a semidefinite-positive left-invariant semielliptic operator that annihilates constants on $\mf{G}\overline{S(V})$.
\end{theorem}
\begin{proof}
    Let $Y=\log_\odot X$ be a random variable on $\R^d\simeq V=\mf{P}\overline{S(V)}$ and let $\vartheta:\overline{S(V)}\longrightarrow \mathcal{C}(B[0,1])$ be the previously introduces canonical mapping (induced from $v\rightarrow \sprod{v}{\cdot}$ $\forall v\in V$). Then the cumulant-generating function $\psi$ of $Y$ can be written as 

    \begin{equation}
        \psi=\vartheta\log_\odot\E{X}=\vartheta A
    \end{equation}

    As $A\in S(V)$, $\psi$ is a polynomial, therefore it must be, because of the Marcinkiewicz theorem, of degree $\leq 2$. On the other hand, it must obey $\psi\geq 0$ and $\psi(0)=0$, otherwise it could not be a cumulant-generating function in general.
\end{proof}

\vs

\begin{example}
    Let $A\in T(V)$ such that there exists a $G(V)$-valued random variable $X$ with $A=\log_\otimes\E{X}$ and $\pi:T(V)\longrightarrow T(V)/[T(V),T(V)]\simeq S(V)$. Then Theorem \ref{Symmetric Marcinkiewicz} implies that $\deg\pi(A)\leq 2$. In particular, this means that tensor polynomials such as $A=e^2_1-e_2^4$ or $A=e_1^2+e_2^2-e_1^2e_2^2$ cannot be cumulants.
\end{example}

\subsection{Hall Bases}

In order to generalize Marcinkiewicz's theorem in the noncommutative setting of $T(V)$, it might be fruitful to review the very useful machinery of Hall basis and Lyndon words. 

\subsubsection{Generalities}
We recall that a magma $M$ is a set endowed with a binary operation, that is, a function $M\times M\longrightarrow M$. It can be seen that the forgetful functor $Magmas\longrightarrow Sets$ has a left adjoint, which takes a set $A$ into the free magma $\mathfrak{m}A$. 

\vs
For our purposes it is enough to consider the set $A$ as being finite, and we will do so in what follows.
\vs

Concretely, the construction of $\mf{m}A$ is given by binary planar trees whose end branches are labelled with elements from $A$, and the multiplication is given by grafting, in the sense that the product $ab$ corresponds to the tree whose left subtree is $a$ and whose right subtree is $b$ (see \cite{Reutenauer} and \cite{MarcoRiccardi2010} for a comprehensive introduction). Notice that, as expected, this operation is NOT associative. Given a tree $h$ of degree $\geq 2$, it is useful to single out its left- and right- subtrees such that $h=h'h"$. In this case, it is customary to write $h=(h',h")$.

\vs

Quotienting for associativity and adding a neutral element gives us the construction of a free monoid $\mf{M}A$ (see \cite{Bourbaki_Alg_1-3}). There is a natural map $\mf{f}:\mf{m}A\longrightarrow \mf{M}A$ factorizing $A$ through the identity. For any tree $h$, $\mf{f}(h)$ is called the foliage of $h$.

\vs

Similarly, quotienting out antisymmetry and the Jacobi identity gives a natural map $\mf{m}A\longrightarrow L(\R^A)$, where $L(\R^A)$ is the free $\R$-Lie algebra generated by $A$.

\begin{remark}
    It is easy to see that the following diagram of forgetful functors commutes:
    
$$
    \begin{tikzcd}
        \tt{LieAlg}\arrow[rr]\arrow[dr]&& \tt{Sets}\\
        & \tt{\R-Mod}\arrow[ur]
    \end{tikzcd}
    $$

    Furthermore, it is easy to check that , if two composable functors $S,T$ have left adjoints $S'.T'$, then $T'S'$ is the left adjoint of $ST$. This is the reason of our notation $L(\R^A)$. Another very elegant way of constructing the free Lie algebra is by taking the primitive elements of the free associative algebra (which is the point of view often used when discussing signatures).
\end{remark}

\vs

In the quest for a convenient basis for the free Lie algebra, Hall sets constitute a remarkable tool. We refer to \cite{Hall},\cite{Reutenauer} and \cite{Melanon1992CombinatoricsOH} for in-depth disquisitions.

\vs

\begin{definition}
    A set $H\subseteq \mf{m}A$ is called a Hall set if the following conditions hold true:

    \begin{itemize}
        \item $A\subseteq H$
        \item $H$ is totally ordered
        \item $h=(h',h")\in H\Rightarrow h\in A \vee h<h"$
        \item $h=(h',h")\in H\Rightarrow (h'\in A\vee h"\leq(h')")$
        \item $h=(h',h")\in \mf{m}A \wedge ( h\in A \vee (h',h"\in H\wedge h<h"\wedge (h'\in A\vee h"\leq (h')")))\Rightarrow h\in H $
    \end{itemize}

    An element of $H$ is called a Hall tree and the foliage of a Hall tree is called a Hall word.
\end{definition}

\vs

It goes without saying that
\begin{lemma}
    Hall sets exist.
\end{lemma}

\vs

Inductive arguments are particularly potent when working with Hall sets. One of their main advantages is (\cite{Melanon1992CombinatoricsOH}):

\begin{theorem}
    The foliage map $\mf{f}$ is injective on Hall trees. Furthermore, if there exist Hall trees $h,h_1,...,h_n$ such that

    \begin{equation}
        \mf{f}(h)=\mf{f}(h_1)\dots\mf{f}(h_n)
    \end{equation}

    then $n=1$ and $h_1=h$.
\end{theorem}

\vs

\begin{theorem}[Factorisation Theorem]
    Given a Hall set $H$, each word in $\mf{M}A$ can be written in a unique way as a decreasing  product of Hall words.
\end{theorem}

\vs

Similarly, sending a Hall tree $h$ to its corresponding Lie polynomial $P_h\in L(\R^A)$ (therefore, inductively on the degree of the tree, $a$ is sent in $P_a=a$ for $a\in A$ and $h=(h',h")$ is sent in $[P_{h'},P_{h"}]$). From this it follows (\cite{Reutenauer})

\vs

\begin{theorem}\label{Hall-Lie basis theorem}
    The Hall polynomial $P_h$ form a basis (as an $\R$-module) of the free Lie algebra $L(\R^A)$.
\end{theorem}

\vs

Putting together the preceding theorem with the PBW theorem we obtain

\begin{theorem}
    Decreasing products of Hall polynomials form a basis for the tensor algebra (the free associative algebra).
\end{theorem}

\vs

\begin{remark}
    It is worth noting that the preceding results are combinatorial in nature and do not depend on the chosen ring. We are, however, interested in modules over the real numbers $\R$. 
\end{remark}

\vs

\subsubsection{Lyndon Words}\label{Section: Lyndon Words}

It will be useful to focus on a specific and very convenient Hall basis, namely the Lyndon words, which were introduced in \cite{Lyndon1954OnBP}. The main references here are \cite{MelanconReutenauer} and \cite{Reutenauer}. 

\vs

Let us put a well-ordering on the letters $A=\lbrace e_1,...,e_d\rbrace$. This induces naturally an ordering on the free monoid $\mf{M}A$ given by the lexicographical order, where $v\leq w$ if the first letter of $v$ is lower than the first letter of $w$ or, if there exists a letter $a$ such that $v=av'$, $w=aw'$, then $v'\leq w'$. In other words, it is the ordering that we would expect from a dictionary of words with the letters in $A$.

\begin{definition}
    A Lyndon word is a word that is smaller than all of its nontrivial right factors.
\end{definition}

\vs

We are interested in the well-known property on Lyndon words inducing a Hall set:

\begin{theorem}
    The Lyndon words with the lexicographical order induce a Hall set $\mf{L}$.
\end{theorem}
\begin{proof}
    We associate trees to Lyndon words in the following way: we map $e_i$ to the tree $t(e_i)$ of degree $1$ and, inductively, if $l$ is a Lyndon word and $l"$ is the smallest right factor of $l$ (in other words, it is the smallest element such that there exists $l'$ with $l=l'l"$), we associate to $l$ the tree $t(l)=(t(l'),t(l"))$. Therefore $t(l')=t(l)'$ and $t(l")=t(l)"$.

    \vs

    Let $\mf{L}=\lbrace t(l)| \text{$l$ is a Lyndon word}\rbrace$. We now prove that it is a Hall set. It is obvious that $A\subseteq \mf{L}$ and that $\mf{L}$ is totally ordered.

    \vs

    By definition, a Lyndon word $l$ is smaller than all of its right factors, hence $t(l)\leq t(l)"=t(l")$. Furthermore, if $t(l)'\notin A$, then $t(l)"\leq t(l')"$, because $t(l')"<t(l)"$ implies, by the definition of the lexicographical order, that $(l')"l"<l"$, which contradicts the choice of $l"$ as the smallest nontrivial right factor of $l$.

    \vs

    Now let us prove the last point, namely 
    
    $$h=(h',h")\in \mf{m}A \wedge ((h<h"\wedge (h'\in A\vee h"\leq (h')"))\vee h\in A)\Rightarrow h\in \mf{L} $$

    We have already seen that $h\in A\Rightarrow h\in \mf{L}$. Let us consider now $h$ of degree $\geq 2$ such that $h<h"$ and $h',h"\in \mf{L}$. Let $l',l"$ be Lyndon words such that $h'=t(l')$ and $h"=t(l")$.  If $h'=e_i\in A$, this means that the first letter $e_j$ of $h"$ strictly greater than $e_i$ (otherwise $h"<h$). As $l"$ is a Lyndon word, it is lesser than all its right factors, and an induction argument shows that this implies that no letter in $h"$ can be lesser than $e_i$. Therefore $l=e_il"$ is lesser than all of its right factors, hence a Lyndon word and $t(l)=h$. 

    \vs

    If, on the other hand, $h'\notin A$ and $h"\leq (h')"$, then $l"$ is the smallest nontrivial right factor of $l=l'l"$ and $l$ is a Lyndon word, as $l<l"$. Furthermore, $t(l)=h$.
\end{proof}

\vs

As Lyndon words engender a Hall set, the Lie polynomials $P_l$ corresponding to Lyndon words $l$ span $L(V)$, and decreasing products thereof span $T(V)$. 

\vs

\section{PBW-Isomorphisms and a Direct Generalization}\label{PBW}

\subsection{Naturality of the Desymmetrization Map}

\vs

We will use the Eulerian idempotent $E_1$ on $T((V))$ to construct a natural coalgebra isomorphism to $S((L(V)))$. As already seen in Lemma \ref{coalgebra morphism-primitive}, $E_1$ is primitive-valued, therefore it maps $T(V)$ onto $L(V)$ (and, on the completed side, $T((V))$ onto $L((V))$). More generally, letting $\mathcal{L}$ be a Lie algebra, it holds that $E_1[\mathcal{L}]$ maps $\mf{U}\mathcal{L}$ onto $\mathcal{L}$. By embedding $\mathcal{L}$ into $S(\mathcal{L})$ and taking the exponential, we obtain a coalgebra morphism $\Xi[\mathcal{L}]:\mathcal{L}\longrightarrow S(\mathcal{L})$, which turns out to be the well-known desymmetrization isomorphism.

\vs

\begin{remark}
    By calling $\iota[\mathcal{L}]$ the canonical injection of $\mathcal{L}$ into $S(\mathcal{L})$, we can write

    \begin{equation}
        \Xi[\mathcal{L}]=\exp_*\iota\log_* \texttt{id}_{\mf{U}\mathcal{L}}=\exp_{*_{S\mf{L}}^{S\mf{L}}}\iota\log_{*_{\mf{U}\mf{L}}^{\mf{U}\mf{L}}} \texttt{id}_{\mf{U}\mathcal{L}}
    \end{equation}

    \vs

    Making the convolutions clear:

    \begin{equation}
        \Xi[\mathcal{L}]=\sum_{k=0}^\infty \frac{1}{k!}\nabla_{S(\mathcal{L})}^{(k)}(\sum_{j=1}^\infty\frac{(-1)^{j+1}}{j}\nabla_{\mf{U}\mathcal{L}}(\texttt{id}_{\mf{U}\mathcal{L}}-\nu_{\mf{U}\mathcal{L}})^{\otimes j}\Delta_{\mf{U}\mathcal{L}}^{(j)})^{\otimes k}\Delta_{\mf{U}\mathcal{L}}^{(k)}
    \end{equation}
\end{remark}

\vs

We choose to work with the desymmetrization map $\Xi$ rather than basis-dependent PBW-isomorphisms (as in \cite{Reutenauer}, \cite{HilgertNeeb}) because of its naturality, which will be used later. A far deeper point of view is taken in \cite{PBW}, where it is made clear also why this does NOT hold in characteristic $>0$.

\vs

\begin{theorem}
    Let $\rho:\tt{Hopf}\longrightarrow \tt{CoAlg}$ be the forgetful functor from Hopf algebras to coalgebras. Then $\Xi$ is a natural isomorphism between $\rho\mf{U}$ and $\rho S$.
\end{theorem}
\begin{proof}
    We begin by proving naturality. Let $\mathcal{L}$ and $\mathcal{R}$ be two Lie algebras and let $\varphi:\mathcal{L}\longrightarrow \mathcal{R}$ be a Lie algebra morphism. We want to prove that the following square commutes:

    \vs

    \begin{equation}
        \begin{tikzcd}
        \rho\mf{U}\mathcal{L}\arrow[dd,"\tt{\Xi[\mathcal{L}]}"]
        \arrow[rr,"\rho\mf{U}\varphi"] &&\rho \mf{U}\mathcal{R}\arrow[dd,"\tt{\Xi[\mathcal{R}]}"]\\ \\
        \rho S\mathcal{L}\arrow[rr,"\rho S\varphi"] && \rho S\mathcal{R}
        \end{tikzcd}
    \end{equation}

    \vs

    Thus, using that $\mf{U}\varphi$ is a coalgebra morphism:
    
    \begin{equation}
        \Xi[\mathcal{R}]\circ \rho\mf{U}\varphi=\exp_*(\iota E_1[\mathcal{R}]\circ \rho\mf{U}\varphi)=\exp_*(\iota(\log_* \mf{U}\varphi))
    \end{equation}

    using that it is an algebra morphism and then that $E_1$ is primitive-valued verily holds:

    \begin{equation}
        \exp_*(\iota(\log_* \mf{U}\varphi))=\exp_*(\iota(\mf{U}\varphi E_1[\mathcal{L}]))=\exp_*(\iota(\varphi E_1[\mathcal{L}]))=\exp_*(S\varphi\iota( E_1[\mathcal{L}]))
    \end{equation}

    \vs

    the conclusion is reached using that $S\varphi$ is an algebra morphism:

    \begin{equation}
        \exp_*(S\varphi\iota( E_1[\mathcal{L}]))=\rho S\varphi\circ\Xi[\mathcal{L}]
    \end{equation}

    \vs

    Naturality being proven, it remains to see that it is an isomorphism. To see this we will construct a natural inverse as simply taking $\sigma[\mathcal{L}]=\exp_*\iota'(\varpi_1[\mathcal{L}])$, where $\iota'[\mathcal{L}]:\mathcal{L}\longrightarrow \mf{U}\mathcal{L}$ is the canonical injection and $\varpi_1[\mathcal{L}]:S(\mathcal{L})\longrightarrow \mathcal{L}$ is the canonical projection (that is indeed the Eulerian idempotent on $S(\mathcal{L})$, as seen in a previous remark). Now a simple check remains to be done via calculation (that $\sigma$ is a natural transformation follows exactly the same way as for $\Xi$, being constructed analogously).

    \vs

    \begin{equation}
    \sigma[\mathcal{L}]\circ\Xi[\mathcal{L}]=\exp_{*_{\mf{U}\mf{L}}^{\mf{U}\mf{L}}}(\iota'(\log_{*_{S\mf{L}}^{S\mf{L}}}\exp_{*_{S\mf{L}}^{S\mf{L}}}\iota(\log_{*_{\mf{U}\mf{L}}^{\mf{U}\mf{L}}}\texttt{id}_{\mf{U}\mathcal{L}})))=\exp_{*_{\mf{U}\mf{L}}^{\mf{U}\mf{L}}}\log_{*_{\mf{U}\mf{L}}^{\mf{U}\mf{L}}}\texttt{id}_{\mf{U}\mathcal{L}}=\tt{id}_{\mf{U}\mathcal{L}}
    \end{equation}

    \vs

    analogously:

    \begin{equation}
    \Xi[\mathcal{L}]\circ\sigma[\mathcal{L}]=\exp_{*_{S\mf{L}}^{S\mf{L}}}(\iota(\log_{*_{\mf{U}\mf{L}}^{\mf{U}\mf{L}}}\exp_{*_{\mf{U}\mf{L}}^{\mf{U}\mf{L}}}\iota'(\log_{*_{S\mf{L}}^{S\mf{L}}}\tt{id}_{S\mathcal{L}})))=\exp_{*_{S\mf{L}}^{S\mf{L}}}\log_{*_{S\mf{L}}^{S\mf{L}}}\tt{id}_{S\mathcal{L}}=\tt{id}_{S\mathcal{L}}
    \end{equation}

    \vs

    This concludes the proof.
\end{proof}

\vs

\begin{remark}
    As usual with natural transformations, we will indicate the object between the brackets only if necessary or unclear from the context. In this light, the expression $\Xi:\mf{U}\mathcal{L}\longrightarrow S\mathcal{L}$ is to be understood as $\Xi[\mathcal{L}]:\mf{U}\mathcal{L}\longrightarrow S\mathcal{L}$.
\end{remark}

\vs

\begin{remark}
    It can be easily seen that $\sigma$ is the symmetrization isomorphism. Truly, letting $v_1,\dots,v_n\in \mathcal{L}$:

    \begin{equation}
        \sigma(v_1\dots v_n)=\exp_*\iota'\varpi_1(v_1\dots v_n)=\frac{1}{n!}\nabla^{(n)}_{\mf {U}\mathcal{L}}\varpi_1^{\otimes n}\Delta^{(n)}_{S\mathcal{L}}=\frac{1}{n!}\sum_{\theta\in S_n}v_{\theta(1)}\dots v_{\theta(n)}
    \end{equation}
\end{remark}

\vs

\begin{remark}
    The Coalgebra isomorphism $\Xi[\mathcal{L}]$ can be prolonged to a coalgebra isomorphism $\hat{\Xi}[\mathcal{L}]:\hat{U}\mathcal{L}\longrightarrow S((\mathcal{L}))$. Here it is crucial that $\mathcal{L}$ be nilpotent, ensuring that $\mathcal{L}=\mf{P}\hat{\mf{U}}\mathcal{L}$. Thus 
    
    \begin{equation}
        \hat{\Xi}[\mathcal{L}]=\exp_{*_{S((\mathcal{L}))}^{S((\mathcal{L}))}}\log_{*_{\hat{\mf{U}}(\mathcal{L})}^{\hat{\mf{U}}(\mathcal{L})}}
    \end{equation}
\end{remark}

\vs

\begin{definition}\label{PBW degree}
    Let $A\in T(V)$. we call the degree of $\Xi A\in S(L(V))$ the PBW-degree (or, equivalently, the Lie degree) of $A$. More generally, given a Lie algebra $\mathcal{L}$ and $A\in \mf{U}\mathcal{L}$, it is defined 
    
    \begin{equation}
        \deg_{PBW}A=\deg_{S(\mathcal{L})}\Xi A
    \end{equation}
\end{definition}

\vs

\begin{remark}
In the case of $\pi_r:L(V)\longrightarrow L^{(r)}(V)$ with $\deg_\otimes A\leq r$, the projection $\pi_r$ preserves the PBW degree. Truly, we can use the Eulerian idempotent (Definition \ref{Eulerian Idempotent}) to decompose $A$ in PBW-homogeneous components:

\begin{equation}
    A=\exp_*\log_*\texttt{id}_{T((V))}A=\sum_{k=0}^\infty \frac{1}{k!}E^{*k}_1 A
\end{equation}

whereby, due to $\mf{U}\pi_r:U(L^{(r)})(V)\longrightarrow T(V)$ being a bialgebra morphism (it is a Hopf algebra morphism, more precisely), implies:

\begin{equation}
    \pi_rE_1^{*k}A=(\pi_r\circ \log_*\tt{id}_{T((V))})^{*k}A=(\log_*\tt{\mf{U}\pi_r})^{*k}A=(\log_*\tt{\tt{id}_{\mf{U}L^{(r)}(V)}})^{*k}\mf{U}\pi_rA
\end{equation}

As such, insofar as each nonzero PBW-homogeneous component $\frac{1}{k!}E_1^{*k}A$ has tensor degree a fortiori $\leq r$, which is the tensor degree of $A$, the corresponding PBW-homogeneous component $\frac{1}{k!}(\log_*\texttt{id}_{\mf{U}L^{(r)}(V)})^{*k}\mf{U}\pi_rA$ of $\mf{U}\pi_rA$ is also nonzero in the same degree. In particular, this applies to the top degree component.

\vs

Another way of seeing this permanence of PBW degree is looking at $A$ as a left-invariant differential operator on $G(V)$, with $\mf{U}\pi_rA$ being a left-invariant differential operator on $G^{(r)}(V)$ (the grouplike elements of $T^{(r)}(V)$) with the same degree as differential operators. However, the PBW degree is precisely the degree as left-invariant differential operators.
\end{remark}

\vs

\begin{remark}
    More generally, the above computation showed that, if $\mf{U}\pi:T(V)\longrightarrow\mf{U}\mathcal{L}$ is a Hopf algebra morphism, it naturally sends PBW homogeneous components either into PBW homogeneous components of the same degree or into $0$, so 

\begin{equation}
    \deg_{PBW}A\geq \deg_{PBW}\mf{U}\pi A
\end{equation}

and

\begin{equation}
    \deg_{PBW}A= \deg_{PBW}\mf{U}\pi A\Leftrightarrow \mf{U}\pi E_1^{*\deg_{PBW}A}A\neq 0
\end{equation}

\end{remark}

\vs

\subsection{A Generalized Marcinkiewicz Theorem}

Let, as usual, $V$ be a finite dimensional vector space and $X$ a $G(V)$-valued random variable. In the sequel, we will denote by $\Xi$ the desymmetrization coalgebra isomorphism between $T((V))$ and $S((L(V)))$. Let $A\in  T(V)$ and $\E{X}=e^A$.

\vs

The main point is relating $\E{X}$ to the moment-generating function of $\log_{\odot}\Xi(X)$, which is an $L(V)$-valued random variable and is encoded, as we have seen, in $S(L(V))$. Truly, let $\xi\in L(V)^*$; therefore, by embedding $L(V)^*$ into $S(L(V))^*$ in the usual way, we have

\begin{equation}
    \E{e^{\sprod{\log_{\odot}\Xi X}{\xi}}}=\E{e^{\sprod{\Xi X}{\xi}}}=\E{\sprod{\Xi X}{\exp_{\shuffle}\xi}}=\sprod{\E{\Xi X}}{\exp_\shuffle \xi}
\end{equation}

here the last step derives from $\Xi$ being a coalgebra isomorphism, ensuring that $\Xi X$ is grouplike, hence a character on $S(L(V))^*$. Furthermore, $(\Xi)^*$ is an algebra morphism, which leads to

\begin{equation}\label{CHF PBW}
    \E{e^{\sprod{\log_\odot\Xi X}{\xi}}}=\E{\sprod{X}{\exp_\shuffle \Xi^*\xi}}=\E{e^{\sprod{X}{\Xi^*\xi}}}
\end{equation}

\vs

\begin{remark}
    Choosing $\Xi$ as the desymmetrization isomorphism and remembering that $\log_\otimes X$ is primitive gives:

    \begin{equation}
    \Xi X=\tt{sym}^{-1} X=\tt{sym}^{-1}\exp_\odot(\log_\otimes X)=\exp_\odot\tt{sym}^{-1}(\log_\otimes X)=\exp_\odot(\dot{\log_\otimes X})
\end{equation}

 thus, letting $L=\log_\otimes X$, we have $\log_\odot\Xi X=\dot{L}$.
\end{remark}

\vs

Equation \eqref{CHF PBW} implies directly the following lemma:

\begin{lemma}
    Let $X$ be a random variable on $G(V)$ such that $\E{X}\in E(V)$. Then the distributions of the real-valued random variables $(\sprod{X}{L})_{L\in L(V)^*}$ determine the distribution of $X$
\end{lemma}
\begin{proof}
    The distribution of $X$ is determined by the distribution of $\log_{\odot}\Xi X$, whose moment-generating function is $(\Xi^{-1})^*L\longrightarrow \E{e^{\sprod{X}{L}}}$ (well-posedness is ensured by the condition $X\in E(V)$).
\end{proof}

\vs

\begin{remark}
    The gist of the preceding lemma is that it suffices to test $X$ with functionals corresponding to dual elements of $L(V)$, which obviates the need of testing $X$ with the whole shuffle algebra.
\end{remark}

\vs

We can deduce more from \eqref{CHF PBW} once we factor in $\E{X}=\exp_\otimes(A)$:

\begin{equation}
    \E{e^{\sprod{X}{\Xi^*\xi}}}=\sprod{\exp_\otimes(A)}{\exp_\shuffle\Xi^*\xi}=\sprod{\Xi\exp_\otimes(A)}{\exp_\shuffle(\xi)}
\end{equation}

\vs

In other words, our method relies on the fact that $G(V)$ has two different Fourier transforms on it: one is the standard commutative Fourier transform on $L(V)$, the other one is the noncommutative Fourier transform on $G(V)$. Due to the shuffle evaluation (which lets us use Marcinkiewicz's theorem, which belongs to the commutative world), what we are truly doing is comparing $\E{X}$ to the moment-generating function of $\log_\otimes X=\log_{\odot}\Xi X$.  From this lens it becomes conceptually very clear what it is that we're doing, and we have the following criterion:

\begin{theorem}\label{Combinatorical Theorem}
    Let $A\in T(V)$. Then there exists a $G(V)$-valued random variable $X$ such that $\E{X}=\exp_\otimes A$ if and only if $S\pi_n\Xi \exp_\otimes A\in S((L^{(n)}(V)))$ corresponds to the moment-generating function of a random variable on $L^{(n)}(V)$ for every $n\in\N$.
\end{theorem}
\begin{proof}
    The direct implication $(\exists X:\log_\otimes\E{X}=A\in T(V)\Rightarrow S\pi_n\Xi \exp_\otimes A \text{ corresponds to a MGF on $L^{(n)}(V)$})$ is clear from the discussion above. Conversely, Let $Y_n$ be a random variable on $L^{(n)}(V)$  such that $\E{\exp_\otimes Y_n}=\exp_\otimes \pi_nA\in \hat{\mf{U}}L^{(n)}(V)$. For $m\geq n$ holds

    \begin{equation}
        \E{\exp_\otimes\pi_nY_m}=\pi_n\E{\exp_\otimes Y_m}=\pi_n\pi_m \exp_\otimes A=\pi_n \exp_\otimes A
    \end{equation}

    implying that $\pi_n Y_m$ is distributed the same as $Y_n$. We conclude by the celebrated extension theorem of Kolmogorov (going back to \cite{Kolmogorov}, see \cite{Klenke} and \cite{Pascucci_2024} for a modern presentation) that there exists an $L((V))$-valued random variable $Y$ such that $\pi_n Y$ is distributed as $Y_n$. Then $X=\exp_\otimes Y$ is the desired random variable on $G(V)$. 
\end{proof}
\vs

\begin{remark}
 The preceding discussion uses only the properties of $\Xi$ that it is a graded coalgebra isomorphism and that it is the identity on $L(V)$. We have chosen to work with the desymmetrization map because it is a natural isomorphism, but naturality has not entered into play yet. Choosing another coalgebra isomorphism $\Xi'$ yields the moment-generating function of $\log_\odot\Xi' X$.
\end{remark}

\vs

We can now prove Theorem \ref{thm:PBW_method}, which we restate here for the reader's convenience.

\vs

\begin{theorem}\label{Marcinkiewicz Supersymmetric}
      Let $\E{X}=\exp_\otimes(A)$ and let $A\in T(V)$. Let us suppose that there exists a surjective Lie algebra morphism  $\pi:L(V)\longrightarrow \mathcal{L}$ onto a finite-dimensional nilpotent Lie algebra $\mathcal{L}$ such that the following conditions are met:
      
      \begin{enumerate}
          \item \begin{equation*}
              \deg_{PBW}A=\deg_{PBW} \mf{U}\pi(A)
          \end{equation*}

          \item There exists a Lie subalgebra $\mathcal{A}\subseteq L(V)$ such that $A\in\mf{U}\mathcal{A}$ and $\pi(\mathcal{A})$ is abelian in $\mathcal{L}$.
      \end{enumerate}
      
      Then $\deg_{S(L(V))} \Xi[L(V)]A\leq 2$. 
\end{theorem}
\begin{proof}
    Let $\mathcal{B}=\pi(\mathcal{A})$. Because $\mathcal{B}$ is abelian, it is a Lie subalgebra of $\mathcal{L}$. We have the following commutative diagram:

    \begin{equation}\label{big diagram}
        \begin{tikzcd}
            & L(V)\arrow[rr,"\pi"]\arrow[dd] & & \mathcal{L}\arrow[dd]\\
            \mathcal{A}\arrow[ru]\arrow[rr]\arrow[dd] & & \mathcal{B}\arrow[ru]\arrow[dd]\\
            & \mf{U}L(V)\arrow[rr, "\mf{U}\pi", pos=0.7]\arrow[dd,"\tt{\Xi[L(V)]}", pos=0.3] & &  \mf{U}\mathcal{L}\arrow[dd, "\tt{\Xi[{\mathcal{L}}]}"]\\
            \mf{U}\mathcal{A}\arrow[ru]\arrow[rr]\arrow[dd, "\tt{\Xi[\mathcal{A}]}"] & & \mf{U}\mathcal{B}\arrow[ru]\arrow[dd, "\tt{\Xi[\mathcal{B}]}", pos=0.7]\\
            & SL(V)\arrow[rr, "S\pi", pos=0.7]& & S\mathcal{L} \\
            S\mathcal{A}\arrow[ru]\arrow[rr]& & S\mathcal{B}\arrow[ru]
        \end{tikzcd}
    \end{equation}

    \vs

    \vs

    The second condition ensures that $\Xi[\mathcal{B}]$ is the canonical isomorphism between the symmetric algebra and the universal enveloping algebra of an abelian Lie algebra. Therefore $\Xi[\mathcal{B}]$ is also an algebra isomorphism, which leads to (understanding $\pi(X)$ be the image of $X$ through the natural map $T((V))\longrightarrow \hat{\mf{U}}\mathcal{L}$ extending $\pi$):

    \begin{equation}
        \E{\Xi[\mathcal{L}]\pi(X)}=\Xi[\mathcal{B}]\exp_\otimes(\pi A)=\exp_\otimes(\Xi[\mathcal{B}]\pi A)=\exp_\otimes(\Xi[\mathcal{L}]\pi A)
    \end{equation}

    \vs

    As $\Xi[\mathcal{L}]$ is a filtered coalgebra isomorphism and  $\E{\Xi[\mathcal{L}]\pi(X)}$ encodes in $S\mathcal{L}$ the moment-generating function of the random variable $\log_{S\mathcal{L}} \Xi[\mathcal{L}]\pi(X)$, Marcinkiewicz's theorem ensures that 

    \begin{equation}
        2\geq\deg\log_\odot(\Xi[\mathcal{L}]\exp_\otimes\pi A)=\deg\log_\odot\exp_\otimes(\Xi[\mathcal{L}]\pi A)=\deg\Xi[\mathcal{L}]\pi A=\deg\pi A
    \end{equation}

    \vs

    Here comes in the first condition, that $\deg A=\deg\pi(A)$ to reach the conclusion that $\deg A\leq 2$.
\end{proof}

\vs

\begin{remark}
    In view of the last section's remark, the truncation with respect to tensor grading $\pi_r:L((V))\longrightarrow L^{(r)}(V)$ satisfies the conditions to apply the theorem whenever $\deg_\otimes A\leq r$. 
\end{remark}

\vs
\subsection{Explicit Computations and Basis Choice}

Theorem \ref{Marcinkiewicz Supersymmetric} has quite an abstract formulation, but it can be made very concrete. The purpose of this subsection is to give examples and to investigate its corollaries and computations related to a basis choice.

\vs

\begin{example}
We can rule out cases such as $\E{X}=\exp_\otimes(A)$, where
    \begin{equation}
  A=  e_1^2 + e_1[e_1,e_2]^2
\end{equation}
has manifestly PBW degree $3$.
Truly, let us choose $\mathcal{L}=L^{(2)}(V)$, the free step-$2$ nilpotent Lie algebra over $V$ and let $\mathcal{A}$ be the Lie algebra generated by $e_1$ and $[e_1,e_2]$ in $L(V)$. Then $\mathcal{B} :=\pi(\mathcal{A})$ is abelian and 
$$\mf{U}\pi(A) = \dot{e}_1^2+\dot{e}_1\dot{e}_{1,2}^2$$
with $\dot{e}_i := \Xi e_i$ being $e_i$ seen in the symmetric algebra.
We see that $\mf{U}\pi(A)$ has the same degree as $A$, so the theorem can be applied to show that there can be no such grouplike-valued random variable $X$ that $\E{X}=\exp_\otimes(A)$.

\vs

More explicitly, let $Y=\pi(X)$. Then $\E{Y}=\exp_\otimes(e_1^2+e_1[e_1,e_2]^2)$ in $\mf{U}L^{(2)}(V)$, where $e_1$ and $e_{1,2}=[e_1,e_2]$ commute. Therefore 

\begin{equation}
    \log_\odot\Xi\exp_\otimes(e_1^2+e_1e_{1,2}^2)=\dot{e}_1^2+\dot{e}_1\dot{e}_{1,2}^2
\end{equation}

\vs

However, $\dot{e}_1^2+\dot{e}_1\dot{e}_{1,2}^2$ has PBW-degree $3>2$, which is impossible due to Marcinkiewicz's theorem on symmetric Hopf algebras.
\end{example}

\vs

Let $B=\lbrace b_1, b_2,\dots\rbrace$ be an ordered basis of a Lie algebra $\mathcal{L}$. Then the PBW construction gives a basis $\mf{U}B$ of $\mf{U}\mathcal{L}$ consisting of increasingly-ordered products of the elements of $B$ (so elements of the type $b_1^{i_1}b_2^{i_2}\dots b_n^{i_n}$). This way too can a (noncanonical) coalgebra isomorphism $\Xi_B:\mf{U}\mathcal{L}\longrightarrow S\mathcal{L}$ be constructed. The fact that this isomorphism is not natural, but depends on the choice of a basis means that diagram \eqref{big diagram} does not necessarily exist, however the following readily applicable corollary holds:

\begin{corollary}
    Let $\E{X}=\exp_\otimes(A)$ and let $A\in T(V)$.Let $B$ be a basis of $L(V)$ and let $B_1.B_2\subseteq B$ such that $\mathcal{A}=Span(B_1)$ is a Lie subalgebra of $L(V)$ and $Span(B_2)$ is a Lie ideal. Let $\mathcal{L}=L(V)/Span(B_2)$, $\pi:L(V)\longrightarrow\mathcal{L}$ be the canonical projection and the following conditions hold:
      
      \begin{enumerate}
          \item \begin{equation}
              \deg_{PBW}A=\deg_{PBW} \pi(A)
          \end{equation}

          \item $A\in \mf{U}\mathcal{A}$ and $\pi(\mathcal{A})$ is abelian.
      \end{enumerate}
      
      Then $\deg_{PBW}A\leq 2$. 
\end{corollary}

\vs

\begin{remark}
    The corollary follows immediately from Theorem \ref{Marcinkiewicz Supersymmetric}, but the proof in this case can also be done using the basis dependent $\Xi_B$, $\Xi_{B_1}$ and $\Xi_{B-B_2}$ instead of the corresponding desymmetrization isomoprhisms. To see where this can come in handy, we give an explicit example. Let us take $B$ be the basis of Lyndon words and let $A=e_2e_1^2$. Then

    \begin{equation}
        \Xi_B(e_2e_1^2)=\dot{e}_2\dot{e}_1^2
    \end{equation}

    but

\begin{equation}
        \Xi(e_2e_1^2)=\frac{1}{3}(3\dot{e}_2\dot{e}_1^2+ 2\dot{e}_{1,2}\dot{e}_1+\dot{e}_{1,1,2})=\dot{e}_2\dot{e}_1^2-\dot{e}_{1,2}\dot{e}_1+\frac{1}{6}\dot{e}_{1,1,2}
\end{equation}
    
\end{remark}

\vs

    To further see the method in action, let us look at the simple case where $A=\varpi(L)$, where $\varpi$ is a polynomial and $L$ is a Lie polynomial:

    \begin{corollary}
    Let $X$ be a $G(V)$-valued random variable with $\E{X}=\exp_\otimes(\varpi(L))$, where $\varpi$ is a polynomial and $L\in L(V)$. Then $\deg \varpi\leq 2$.
\end{corollary}
\begin{proof}
    Let $\mathcal{A}$ be $Span(A)$. It is obviously an abelian Lie subalgebra of $L(V)$, so we can conclude by Theorem \ref{Marcinkiewicz Supersymmetric} directly.
\end{proof}

\vs

\begin{remark}
    To showcase the strength of the argument using natural maps in Theorem \ref{Marcinkiewicz Supersymmetric}, we show now a proof using the same method, but the basis of Lyndon words:

    Let $L_r$ be the lowest-order homogeneous component of $L$ with respect to the tensor degree. By projecting, we get
$$
    \begin{tikzcd}
         L(V)\arrow[r,"\pi_r"]\arrow[d] & L^{(r)}(V)\arrow[d] \\
        \mf{U}L(V)\arrow[r,"\mf{U}\pi_r"]\arrow[d,"\Xi_B"] & \mf{U}L^{(r)}(V) \arrow[d,"\Xi_B"]\\
        S(L(V))\arrow[r] & S(L^{(r)}(V))
    \end{tikzcd}
    $$

    \vs

    Now $\E{\pi_r X}=\exp_\otimes(\varpi(L_r))$. We can conclude by applying Theorem \ref{Marcinkiewicz Supersymmetric} taking $\mathcal{A}=S$

    Now we write $L_r$ in the basis of Lyndon words, in order to apply $\Xi$ more easily. Therefore, where each Lyndon polynomial $P_{h_k}$ has tensor degree $r$.

    \begin{equation}
        L_r=\sum_{k=1}^n \alpha_kP_{h_k}
    \end{equation}

    The key relation is that in $L^{(r)}(V)$ we have

    \begin{equation}
        [P_{h_1},P_{h_j}]=0 \hspace{0,3 cm} \forall i,j\in [1,n]_\N
    \end{equation}

    \vs

    Let $\mf{L}\subseteq L^{(r)}(V)$ be the Lie algebra generated by $P_{h_1}\dots P_{h_n}$. Then $\mf{L}$ is an abelian Lie algebra and we have the following commutative diagram

    \begin{equation}
        \begin{tikzcd}
            \mf{L}\arrow[r]\arrow[d] & L^{(r)}(V)\arrow[d] \\
            \mf{U}\mf{L}\arrow[r]\arrow[d, "\Xi_r"] & \mf{U}L^{(r)}(V)\arrow[d, "\Xi_r"] \\
            S\mf{L}\arrow[r] & SL^{(r)}(V)
        \end{tikzcd}
    \end{equation}

    however, as $\mf{L}$ is abelian, $\mf{U}\mf{L}$ is abelian and PBW isomorphism $\Xi_r|_{\mf{U}\mf{L}}$ is also an algebra isomorphism onto $ S\mf{L}$. Therefore

    \begin{equation}
        \Xi_r\exp_\otimes(\varpi(L_r))=\exp_\odot(\varpi(\dot{L_r}))
    \end{equation}

    Therefore $\deg\varpi\leq 2$.
\end{remark}
\vs

A more general corollary and very explicit of Theorem \ref{Marcinkiewicz Supersymmetric} is the following:

\vs

\begin{corollary}\label{Marcinkiewicz Supersymmetric Corollary}
      Let $\E{X}=\exp_\otimes(A)$ and let $A=\sum_{l=1}^n \alpha_lP_{w_l}$ in the basis given by decreasing products of Lyndon polynomials be of degree $N$. Let each decreasing product $P_{w_l}=P_{h_{l_1}}^{i_{l_1}}\dots P_{h_{l_{|l|}}}^{i_{l_{|l|}}}$ contain mutually Lie-independent Lyndon polynomials (in the sense that they freely generate a Lie subalgebra) and let all the other $P_{w_j}$ contain in their factorization Lyndon polynomials, each of which, when jointed with the constituents of $P_{w_l}$, freely generates Lie subalgebra. Then $N\leq 2$. 
\end{corollary}
\begin{proof}
   We can assume without loss of generality that $\deg A=\deg P_{w_1}$. To this effect, let, for $k\in[2,n]_\N$, $P_{h_k}$ be a Lyndon polynomial in $P_{w_k}$ that is Lie independent from all the Lyndon polynomials appearing in $P_{w_1}$. Let $\mf{I}$ be the Lie ideal in $L(V)$ generated by the $P_{h_k}$ and the commutators of the Lyndon polynomials appearing in the factorization of $P_{w_1}$. Let $\mf{L}=L(V)/\mf{I}$ be the quotient Lie algebra and let $\pi:L(V)\longrightarrow \mf{L}$ be the canonical projection. Let $\mf{Q}$ be the Lie subalgebra of $\mf{L}$ generated by the images through $\pi$ of the Lyndon polynomials appearing in the factorization of $P_{w_1}$.

    \vs

    Therefore we have the following ingredients: $\mf{Q}$ is commutative, $\E{\pi(X)}=\exp(\alpha_1\pi(P_{w_1}))$, $\pi(P_{w_1})$ has the same Lie degree as $P_{w_1}$ (here is where the Lie independence of the factors came in) and $\pi(P_{w_1})\in \mf{Q}$. We have the same diagram as before

    \begin{equation}
        \begin{tikzcd}
            \mf{Q}\arrow[r]\arrow[d] & \mf{L}\arrow[d] \\
            \mf{U}\mf{Q}\arrow[r]\arrow[d, equal] & \mf{U}\mf{L}\arrow[d, "\Xi_{\pi(B)}"] \\
            S\mf{Q}\arrow[r] & S\mf{L}
        \end{tikzcd}
    \end{equation}

    \vs

    Therefore $\E{\Xi_B\pi(X)}=\exp(\alpha_1\pi(\dot{P}_{w_1}))$. Thus $\deg \pi(\dot{P}_{w_1})\leq 2$, but we have already seen that $\deg P_{w_1}=\deg \pi(L_{w_1})$, which leads to the conclusion

    \begin{equation}
        \deg P_{w_1}\leq 2
    \end{equation}

    Repeating the same procedure for the other monomials finishes the proof.
\end{proof}

\vs

\section{A Weighted Spectral Argument}
\label{weighted-spectral-argument}

In this section, we present a version of the Marcinkiewicz theorem for signatures based on spectral analysis of representations.
The basic idea is inspired by an elementary proof of the classical Marcinkiewicz theorem from \cite[Theorem 3.3.1]{Linnik1964}.

Fix a basis $e_1,\ldots,e_d$ of $V$ and positive weights
$w=(w_1,\ldots,w_d)$.  Define
\begin{equation}\label{weighted dilation}
     \deg_w(e_{i_1}\cdots e_{i_m})=w_{i_1}+\cdots+w_{i_m},
 \qquad \delta_R^w(e_i)=R^{w_i}e_i \quad (R>0).
\end{equation}

For a nonzero polynomial $A\in T(V)$, write $D=\deg_w A$ for its
largest weighted degree and $A_D$ for its component of weight $D$.
The weighted degree of a Lie polynomial is defined by its expression
in $T(V)$.  Because each $\delta_R^w$ preserves primitive elements,
every weighted-homogeneous component\footnote{A polynomial is called 
weighted-homogeneous if all tensors appearing with 
nonzero coefficient have the same weighted degree.}
of a Lie polynomial is again a
Lie polynomial.
For the reader's convenience, we restate Theorem \ref{thm:WS_method}, which is the main result of this section.

\begin{theorem}
\label{thm:weighted-spectral-obstruction}
Let $A\in T(V)$ be a real tensor polynomial.  Suppose there are
positive weights $w$ such that its highest weighted component is
\[
                 A_D=cH^k,
\]
where $c\in\mathbb R\setminus\{0\}$, $k\geq3$ is an integer, and
$H\in L(V)\setminus\{0\}$ is a Lie polynomial.
Then there is no $G(V)$-valued random variable $X$ satisfying
\[
                   \log_\otimes\mathbb E[X]=A.
\]
\end{theorem}

We first isolate a spectral necessary condition for an arbitrary
leading component.  For a finite-dimensional complex vector space
$W$ and $B\in\texttt{End}_{\C}(W)$, let $\sigma(B)$ denote the set of eigenvalues of $B$ and set
\[
 s(B)=\max\{\operatorname{Re}\lambda:\lambda\in\sigma(B)\}\;.
\]
For an operator $C$ let
\[
\mathcal S_{\max}(C) = \bigoplus_{\lambda\in\sigma(C),\;\operatorname{Re}\lambda=s(C)} \ker(C-\lambda I)^{m_\lambda}
\]
denote the sum of
its generalized eigenspaces corresponding to eigenvalues with real
part equal to $s(C)$,
where $m_\lambda$ is the multiplicity of $\lambda$ as a root of the characteristic polynomial of $C$.

For any real algebra morphism $N\colon T(V)\to M_n(\C)$, define a
second algebra morphism
\[
 \mathcal D_N\colon T(V)\longrightarrow
      \texttt{End}_{\C}(M_n(\C)),
 \qquad
 \mathcal D_N(e_i)(T)=N(e_i)T+TN(e_i)^*.
\]
Writing $\Delta a=\sum_{(a)}a_{(1)}\otimes a_{(2)}$, this is
\begin{equation}\label{eq:weighted-second-moment-coproduct}
 \mathcal D_N(a)(T)
  =\sum_{(a)}N(a_{(1)})\,T\,N(a_{(2)})^*.
\end{equation}
In particular, if $g$ is grouplike and $H$ is a Lie polynomial (thus primitive), then
\begin{equation}\label{eq:weighted-second-moment-special}
 \mathcal D_N(g)(T)=N(g)TN(g)^*,\qquad
 \mathcal D_N(H)(T)=N(H)T+TN(H)^*.
\end{equation}

\vs

Before jumping to the proof, we premit a lemma that leverages $X$ being grouplike to find conditions on the leading component of the cumulant through matrix representations:

\begin{lemma}[Necessary conditions on the leading component]
\label{lem:weighted-spectral-criterion}
Suppose $\log_\otimes\mathbb E[X]=A\in T(V)$ for a grouplike-valued random
variable $X$, and let $P=A_D$ be its highest component of positive
weighted degree $D>0$ for some positive weights $w$.
For every matrix evaluation $N$ as above put
\[
 B=N(P),\qquad C=\mathcal D_N(P).
\]
Then
\begin{equation}\label{eq:weighted-spectral-inequality}
       2s(B) \leq s(C)
\end{equation}
and
\begin{equation}\label{eq:weighted-positive-top-eigenspace}
 \mathcal S_{\max}(C)\cap\{T\in M_n(\C):
       T=T^*\geq0\} \neq\{0\}.           
\end{equation}
\end{lemma}

\begin{proof}
For $R>0$ let $N_R(e_i)=R^{w_i}N(e_i)$ and set
\[
 B_R=N_R(A),\qquad C_R=\mathcal D_{N_R}(A).
\]
The defining property of the weighted degree gives, in operator norm as $R\to\infty$,
\begin{equation}\label{eq:weighted-scaling-limits}
          R^{-D}B_R\longrightarrow B,
       \qquad R^{-D}C_R\longrightarrow C.
\end{equation}
The second limit holds because $\mathcal D_{N_R}(e_i)=
R^{w_i}\mathcal D_N(e_i)$ (the weights and $R$ are real).

Here and below matrix evaluations can be interchanged with
expectations, including for the second moment.  For completeness,
write $m=\mathbb E[X]=e^A$ and use the coefficient $\ell^1$-norm
in the chosen word basis.  The shuffle identities for grouplike
series give, for each tensor degree $j$,
\[
  \mathbb E\|X_j\|_1^2
    \leq d^{2j}\binom{2j}{j}\|m_{2j}\|_1
    \leq (4d^2)^j\|m_{2j}\|_1.
\]
Since $A$ is a polynomial, the series $e^A$ has infinite radius of
convergence in each coefficient norm: for every $r>0$,
$\sum_j r^j\|m_j\|_1<\infty$.  The displayed estimate and
Minkowski's inequality therefore imply that
$\sum_j r^j\|X_j\|_1$ belongs to $L^2$ for every $r>0$.
Consequently $N_R(X)$ is square-integrable and all the following
expectation identities hold (first for finite truncations, then by
$L^2$ convergence).

By \eqref{eq:weighted-second-moment-special},
\begin{equation}\label{eq:weighted-positive-map}
  e^{C_R}(T)=\mathbb E\big[N_R(X)T N_R(X)^*\big].
\end{equation}
Thus $e^{C_R}$ preserves the cone of positive semidefinite Hermitian
matrices.
The Perron--Frobenius theorem for positive maps on finite-dimensional $C^*$-algebras (see, e.g. \cite[Theorem 2.5]{Evans78})
therefore implies the existence of a non-zero $T_R\geq0$ such that
\[
  e^{C_R}T_R=r(e^{C_R})T_R=e^{s(C_R)}T_R.
\]
Here $r(B)=\max\{|\lambda|:\lambda\in\sigma(B)\}$ denotes the spectral radius of a finite-dimensional operator $B$,
and we used that, by the spectral mapping theorem, $r(e^B)=e^{s(B)}$.
Normalizing, we may assume that $\Tr T_R=1$.

Every spectral component of $T_R$ for $C_R$ corresponds to an
eigenvalue $\lambda$ satisfying $e^\lambda=e^{s(C_R)}$; in
particular $\operatorname{Re}\lambda=s(C_R)$ and $T_R\in\mathcal S_{\max} (R^{-D}C_R)$.
Choose a contour $\Gamma$ enclosing all eigenvalues of $C$ with real part $s(C)$, but no other eigenvalues.
Let $\Pi = \frac{1}{2\pi i}\int_\Gamma(\lambda-C)^{-1}d\lambda$ be its Riesz projection, and similarly for $\Pi_R$ with $C$ replaced by $R^{-D}C_R$.
Then, by \eqref{eq:weighted-scaling-limits}, $\Pi_R\to\Pi$ and, for all $R$ large enough, $\mathcal S_{\max}(R^{-D}C_R)\subset\Ran\Pi_R$ and thus $\Pi_R T_R = T_R$.
Passing to a subsequence,
$T_R$ converges to a positive semidefinite matrix $T$ with $\Tr T=1$ and which satisfies $\Pi T=T$ and thus $T\in \Ran\Pi = \mathcal S_{\max}(C)$.
This proves
\eqref{eq:weighted-positive-top-eigenspace}.

To prove \eqref{eq:weighted-spectral-inequality},
let $\norm{\cdot}_F$ denote the norm induced by the Frobenius inner product $\sprod{A_1}{A_2}_F=\Tr(A_1^*A_2)$.
Jensen's inequality and
\eqref{eq:weighted-positive-map} imply
\begin{equation}\label{eq:2sBR}
 e^{2s(B_R)}
  \leq\|e^{B_R}\|_F^2
   =\|\mathbb E[N_R(X)]\|_F^2
   \leq\mathbb E\|N_R(X)\|_F^2
  =\Tr\big(e^{C_R}(I)\big)
   \leq n\|e^{C_R}\|_{F\to F}.
\end{equation}
Remark that $\lim_{a\to\infty}a^{-1}\log\|e^{a Z_a}\|_{F\to F} = s(Z)$ for any sequence $Z_a \to Z$,
which follows readily from the spectral radius formula.
Applying this with $a=R^D$ and $Z_a=R^{-D}C_R$, using \eqref{eq:weighted-scaling-limits}, gives
\[
\lim_{R\to\infty}R^{-D}\log\|e^{C_R}\|_{F\to F}=s(C).
\]
The conclusion now readily follows from \eqref{eq:weighted-scaling-limits}, \eqref{eq:2sBR}, and continuity of the spectrum.
\end{proof}

\vs

Now we are ready to prove the theorem.

\vs

\begin{proof}[Proof of Theorem \ref{thm:weighted-spectral-obstruction}]
Write $P=cH^k$.
Since $P$ is weighted-homogeneous, so is $H$.
Let $h=\deg_w H$, so $D=kh$.
We first choose a linear map
$M\colon V\to M_n(\C)$, extended canonically to $M\colon T(V)\to M_n(\C)$, such that
$M(H)\neq0$ and
$M(e_i)\in\mathfrak u(n)$.
Such a map exists, see e.g. \cite[Theorem 4.8]{IlyaLyons} or \cite[Corollary~1.10]{Li_24},
or alternatively, note that the real vector space
$\mathfrak u(n)$ is Zariski dense in its complexification
$M_n(\C)$,
so any (complex-valued) polynomial vanishing identically on $\mathfrak u(n)$ must vanish on all of $M_n(\C)$.
In particular, $M(H)$ is normal and has a nonzero purely imaginary
eigenvalue.

For any $\theta\in\mathbb R$, define
\[
N_\theta(e_i)=e^{i\theta w_i}M(e_i).
\]
Weighted homogeneity of $H$ gives
\[
N_\theta(H)=e^{i\theta h}M(H).
\]
In particular, $N_\theta(H)$ is normal with eigenvalues on the line $e^{i\theta h}i\R$, so its eigenvalues have the form
\[
\mu_j=t_j\omega,\qquad
t_j\in\mathbb R,\qquad |t_j|\leq a,
\]
for some $a>0$ with some $t_j$ equal to $a$
and where $\omega$ can be chosen as any complex number with $|\omega|=1$ by choosing $\theta$ appropriately.

Apply
Lemma \ref{lem:weighted-spectral-criterion} to $P=cH^k$ and $N=N_\theta$.
On the one hand, since $P=cH^k$,
\[
B = N_\theta(P) = c N_\theta(H)^k.
\]
On the other hand, since $N_\theta(H)$ is a Lie polynomial,
\[
 C=\mathcal D_N(P)=c\mathcal L^k,
 \qquad \mathcal L(T)=N_\theta(H) T+T N_\theta(H)^*.
\]
Since $N_\theta(H)$ is normal, the operator $C\in\texttt{End}(M_n(\C))$ is also normal.
In an orthonormal eigenbasis of $N_\theta(H)$, the matrix units $E_{ij}$
diagonalize $C$ because
\[
       C(E_{ij})=c(\mu_i+\overline\mu_j)^k E_{ij}.
\]
In particular,
\[
       C(E_{ii})=d_iE_{ii},\qquad
       d_i=c(2\operatorname{Re}\mu_i)^k\in\mathbb R.
\]
By \eqref{eq:weighted-positive-top-eigenspace}, there exists non-zero, positive $T \in \mathcal S_{\max}(C)$.
Writing $T = \sum_{ij} t_{ij} E_{ij}$, there exists $i$ such that $t_{ii} > 0$.
Because $T \in \mathcal S_{\max}(C)$
and $C$ is diagonal in the $E_{ij}$ basis, this
implies $t_{ij}=0$ whenever $\Re c(\mu_i+\overline\mu_j)^k<s(C)$.
Since $t_{ii} > 0$, it follows that $d_i=s(C)$,
hence
\begin{equation}\label{eq:weighted-diagonal-spectral-bound}
              s(C)=\max_i c(2\operatorname{Re}\mu_i)^k.
\end{equation}
Combining \eqref{eq:weighted-spectral-inequality} and
\eqref{eq:weighted-diagonal-spectral-bound} yields
\begin{equation}\label{eq:weighted-final-inequality}
       2s(cN_\theta(H)^k)\leq\max_i c(2\operatorname{Re}\mu_i)^k.
\end{equation}

Suppose first that $c>0$.  Since $k\geq3$, there exists a $k$-th
root of unity $\omega$ with
$|\operatorname{Re}\omega|\leq\frac12$.
Choose $\theta$ above so that the
eigenvalue of $N_\theta(H)$ with the largest modulus is $a\omega$.  As $\omega^k=1$ and
$|t_j|\leq a$, we have
\[
 s(cN_\theta(H)^k)=ca^k,
 \qquad
 \max_i c(2\operatorname{Re}\mu_i)^k
 \leq ca^k,
\]
which contradicts \eqref{eq:weighted-final-inequality}.

If $c<0$ and $k$ is odd, replace $H$ with $-H$ and $c$ with $-c$ to reduce to the
previous case.  If $c<0$ and $k$ is even, choose instead
$\omega=e^{i\pi/k}$.  Then $\omega^k=-1$, so
\[
 s(cN_\theta(H)^k)=|c|a^k>0,
 \qquad
 \max_i c(2\operatorname{Re}\mu_i)^k\leq0,
\]
again contradicting \eqref{eq:weighted-final-inequality}.
This finishes the proof.
\end{proof}

\begin{corollary}
Let $L\in L(V)$ be a nonzero (not necessarily homogeneous) Lie
polynomial, $P(t)\in\mathbb R[t]$ have degree $k\geq3$, and let
$Q\in T(V)$ satisfy
$\deg_\otimes Q<k\deg_\otimes L$ (allowing $Q=0$).
Then there is no grouplike-valued random variable $X$ such that
\[
                 \log_\otimes\mathbb E[X]=P(L)+Q.
\]
\end{corollary}

\begin{proof}
Set $w_i=1$ for all generators $e_i$.
If $H$ is the highest nonzero
tensor-homogeneous component of $L$, and $c$ is the leading
coefficient of $P$, then the highest tensor-homogeneous component
of $P(L)+Q$ is $cH^k$,
from which we conclude by
Theorem \ref{thm:weighted-spectral-obstruction}.
\end{proof}

\begin{example}
For two generators $e_1,e_2$, define $H_1=[e_1,e_2]$ and
$H_{j+1}=[H_j,e_2]$.  For any integer $m\geq2$, consider
\[
              A=H_1^2+H_2^3+H_m^2.
\]
With weights $w_1=2m$ and $w_2=1$, the three displayed terms have
weighted degrees $4m+2$, $6m+6$ and $6m$, respectively.  The
unique top component is $H_2^3$, so
Theorem \ref{thm:weighted-spectral-obstruction} excludes this $A$.
\end{example}

\vs

\section{Cumulants and the Central Limit Theorem}\label{Section: CLT}

The cornerstone of this section is the central limit theorem on Lie groups due to Wehn {\cite{Wehn_1}}, \cite{Wehn_2}, \cite{Wehn_PhD}].

\vs

We will adapt the statement of this well-known theorem, taken from \cite{breuillardRW}, to our context :

\begin{theorem}[Wehn]\label{CLT}
    Let $r>0$ and $(X_{n,k})_{n\geq k\geq 1}$ be a triangular array of random variables with values in $G^{(r)}(V)$ such that their moment-generating functions exist on a neighbourhood of $0$ and for every fixed $n$ the $(X_{n,k})_{k}$ are independent and identically distributed. Assume there exist $P\in L(V)$, $Q\in L(V)\otimes L(V)$ such that, for some test function $\eta\in\mathcal{D}(G^{(r)}(V))$ that is identically equal to $1$ in a neighbourhood of the identity, the following conditions are satisfied

    \begin{align}
\E{\eta(X_{n,1})\log_\otimes X_{n,1}} &= \frac{1}{n}P + o\!\left(\frac{1}{n}\right), \\
\E{\eta(X_{n,1})(\log_\otimes (X_{n,1})\otimes\log_\otimes (X_{n,1}))} &= \frac{1}{n}Q + o\!\left(\frac{1}{n}\right), \\
\mathbb{P}(X_{n,1}\in U^c) &= o\!\left(\frac{1}{n}\right)
\quad \text{for every neighborhood $U$ of the identity in $G$.}
\end{align}

Then the sequence $S_n=\prod_{k=1}^n X_{n,k}$ converges in distribution to a random variable $Y_1$, which is distributed as the Brownian diffusion at time $1$ with generator

$$L_Y=P(iD)+\frac{1}{2}Q(iD\otimes iD)$$
\end{theorem}

\vs

\begin{remark}
    Here $P(iD)$ (respectively $Q(iD)$) denotes the first-order (resp. second order) left-invariant differential operator corresponding to $P$ (resp. $Q$). In coordinates, let $(L_j)_{j\in I}$ be a basis of $L(V)$. The first two conditions amount to the existence of scalars $P_j$, $Q_{jk}$ such that 

    \begin{align}
\E{\log_\otimes X_{n,1}} &= \frac{1}{n}\sum_{j}P_jL_j + o\!\left(\frac{1}{n}\right), \\
\E{\log_\otimes (X_{n,1})\otimes\log_\otimes (X_{n,1})} &= \frac{1}{n}\sum_{j,k}Q_{j,k}L_j\otimes L_k + o\!\left(\frac{1}{n}\right). \\
\end{align}

Then, remembering that the Lie elements are the first-order left-invariant differential operators on $G^r(V)$, we get

$$L_Y=\sum_j P_jL_j(iD)+\frac{1}{2}\sum_{j,k}Q_{j,k}L_j(iD)L_k(iD)$$

\end{remark}

\vs

\vs

The next theorem can make use of the flexibility provided by weighted dilations $\delta_R^w$ \eqref{weighted dilation}. To algebraically accommodate the weights, we notice that, for $r
\in \N$, $\mathcal{I}^w_{r}=\texttt{Span}\lbrace v\in L(V)|(\exists r')(r'>r\wedge (\forall \lambda)(\lambda>0\Rightarrow \delta^w_\lambda v=\lambda^{r'}v))\rbrace$ is a Lie ideal of $L(V)$. To see this, let $v\in\mathcal{I}^w_{r}$ and $w\in L(V)$. Without loss of generality, we can consider $v$ and $w$ be weight-homogeneous, as there exists a basis of weight-homogeneous elements (for example Lyndon polynomials), or respective weight $r'>r$ and $k$. Thus $\delta^w_\lambda [v,w]=[\delta^w_\lambda v,\delta^w_\lambda w]=\lambda^{r'+k}[v,w]$. 

\vs

As such, we define the weighted-truncated nilpotent Lie algebras through

\begin{equation}\label{weighted nilpotent Lie algebra}
    \pi_r^w:L(V)\longrightarrow L(V)/\mathcal{I}^w_r=L^{(r),w}(V)
\end{equation}

\vs

Furthermore, we denote the enveloping algebra of $L^{(r),w}(V)$ in the category of unital associative augmented algebras with step $r$-nilpotent augmentation ideal  by $T^{(r),w}(V)$. This notation is justified, because

\begin{equation}
    T^{(r),w}(V)=T(V)/\lbrace u| u\in T(V)\wedge \text{ $u$ has $w$-weighted degree $>r$}\rbrace
\end{equation}

\vs

\begin{theorem}\label{CLT Marcinkiewicz}
    Let $A\in T(V)$ be such that there exists a grouplike-valued random variable $X$ satisfying $\log_\otimes\E{X}=A$. Let $e_1\dots, e_d$ be a basis of $V$ and $w\in (\N^*)^d$ be a weighting. Letting $r\in \N$ and $P_r$ be the nonzero homogeneous component of $A$ of the lowest tensor degree with weight $w$ (in the sense that $\delta_\lambda^wP_r=\lambda^rP_r$), it holds that $P_r\in L(V)+L(V)L(V)$. Furthermore, the quadratic component of $P_r$ is semipositive-definite.
\end{theorem}
\begin{proof}

$\E{X}=\exp_\otimes(A)$ implies a fortiori that $A\in T_0(V)$ (hence the degree $0$ component of $A$ is null, or in terms of the counit $\varepsilon(P)=0$), which implies $r\geq 1$ whenever $A\neq 0$. If $A$ is $0$, then $X$ is concentrated in $1$ and there is nothing else to prove. We hence set forth to prove the case $A\neq 0$.
   
\vs

We notice that, if $\varepsilon(v)=0$, then $\delta^w_\lambda\log_\otimes(1+v)=\log(\delta^w_\lambda(1+v))=\log_\otimes(1+\delta^w_\lambda v)$.

\vs

Let $(X_i)_{i\in\N}$ be a sequence of i.i.d. random variables on $G(V)$ with the same distribution as $X$. Then

\begin{equation}
    \E{\Pi_{k=1}^n\delta^w_\lambda X_k}=\exp_\otimes(n\delta^w_\lambda A)
\end{equation}

If we choose $\lambda=n^{-\frac{1}{r}}$ and send $n$ to infinity, the right-hand side of the equation above will converge to $\exp_\otimes(P_r)$, the exponential of the homogeneous component of lowest order of $A$, namely $P_r$. 

\vs

We project everything on $G^{r,w}(V)$), the grouplike elements of $T^{(r),w}(V)$, and consider the triangular array $Y_{n, k}=\delta^w_{n^{-\frac{1}{r}}}\pi^w_r X_k$ and the partial products $S_n=\prod_{k=1}^n Y_{n,k}$. It is worth noticing that the $(Y_n^k)_{k\geq 1}$ are independent and identically distributed. To use a central limit theorem (Theorem \ref{CLT}), we need bounds on the expectations of $\log_\otimes Y_{n,1}$ and $\log_\otimes Y_{n,1}\otimes \log_\otimes Y_{n,1}$. 

\vs

To this effect, we observe that $\E{Y_{n,1}}=\delta^w_{n^{-\frac{1}{r}}}\pi^w_{r}\E{X_{1}}=\exp_\otimes{(\frac{1}{n}P_r)}=1+\frac{1}{n}P_r$. Hence, reminding us that on $T^{(r),w}(V)$ the logarithm is polynomial: $\log_\otimes(1+x)=\sum_{j=1}^r\frac{(-1)^{j+1}}{j}x^j$ (where $x\in T^{(r),w}_0(V)$), Lemma \ref{Grouplike moments from expectation} ensures, insofar as $E_1$ be the Eulerian idempotent, that the following holds:

\begin{equation}
    \E{\log_\otimes Y_{n,1}}=\delta^w_{n^{-\frac{1}{r}}}\pi^w_{r}\E{\log_\otimes X_{1}}=\delta^w_{n^{-\frac{1}{r}}}\pi^w_{r}E_1\exp_\otimes A=\frac{1}{n}\pi_r^wE_1P_r
\end{equation}

and

\begin{equation}
    \E{\log_\otimes Y_{n,1}\otimes\log_\otimes Y_{n,1}}=(\delta^w_{n^{-\frac{1}{r}}}\pi_r^w\otimes \delta^w_{n^{-\frac{1}{r}}}\pi^w_{r})E_1^{\otimes 2}\Delta \exp_\otimes A=\frac{1}{n}(\pi_r^wE_1\otimes \pi_r^wE_1)\Delta P_r
\end{equation}

\vs

Now let $U$ be a neighbourhood of the unit in $G^{(r)}(V)$ and let $\varrho>0$ be such that $B(0,\varrho)\subseteq \log U$. Let $\delta_\lambda$ be the unweighted dilation operator defined in \eqref{dilations on T((V))}. Then, due to the fact that all the weights are greater or equal to $1$, it holds (in a norm induced by a norm on $V$):

\begin{equation}
    \norm{\delta_{n^{\frac{1}{r}}}v}\leq \norm{\delta^w_{n^{\frac{1}{r}}}v} ,\hspace{0,2 cm} \forall v\in L^{(r),w}(V)
\end{equation}

whence

\begin{equation}
    \mathbb{P}(Y_{n,1}\in U^c)= \mathbb{P}(\log_\otimes \pi^w_rX\notin \delta^w_{n^{\frac{1}{r}}}\log U)\leq\mathbb{P}(\log_\otimes \pi^w_rX\notin \delta^w_{n^{\frac{1}{r}}}B(0,\varrho))\leq \mathbb{P}(\log_\otimes \pi^w_rX\notin \delta_{n^{\frac{1}{r}}}B(0,\varrho))
\end{equation}

\vs

Furthermore, as $n^\frac{1}{r}B(0,\varrho)\subseteq\delta_{n^{\frac{1}{r}}}B(0,\varrho)$, we deduce

\begin{equation}
\mathbb{P}(\log_\otimes \pi^w_rX\notin \delta_{n^{\frac{1}{r}}}B(0,\varrho))\leq\mathbb{P}(\norm{\log_\otimes\pi^w_r X}\geq n^\frac{1}{r}\varrho)
\end{equation}

On the other hand, the fact that $\E{X}\in E(V)$ gives us the existence of all the moments, and for $p\geq 1$ Markov's inequality gives us

$$\E{\norm{\log_\otimes \pi^w_rX}^p}\geq (n^{\frac{1}{r}}\varrho)^p\mathbb{P}(\norm{\log_\otimes \pi^w_rX}\geq n^{\frac{1}{r}}\varrho)$$

\vs

Therefore

\begin{equation}
    \mathbb{P}(Y_{n,1}\in U^c)\leq n^{-\frac{p}{r}}\varrho^{-p}\norm{ \log_\otimes \pi^w_rX}_{p}^p
\end{equation}

Choosing $p>r$ ensures

\begin{equation}
    \mathbb{P}(Y_{n,1}\in U^c)=o(\frac{1}{n})
\end{equation}

\vs

To apply Wehn's Central Limit Theorem the expectation and variance conditions have to be checked on a truncated logarithm. To this end, let $\eta\in\mathcal{D}(G^{(r),w}(V))$ be a test function satisfying the pointwise bound $0\leq \eta\leq 1$ that is identically equal to $1$ in a $U$ neighbourhood of the identity. Choosing a norm $\norm{\cdot}$ induced by a scalar product $\sprod{\cdot}{\cdot}$ of $L^{(r),w}(V)$ (as it is a finite-dimensional space, the choice does not matter for our purposes):

\begin{equation}
    \norm{n\E{(\eta(Y_{n,1})-1)\log_\otimes Y_{n,1}}}\leq n\E{|\eta(Y_{n,1})-1|\norm{\log_\otimes Y_{n,1}}}\leq n\E{\norm{\log_\otimes Y_{n,1}}^2}^\frac{1}{2}\E{|\eta(Y_{n,1})-1|^2}^\frac{1}{2}
\end{equation}

noticing that 

\begin{equation}
    n\E{\norm{\log_\otimes Y_{n,1}}^2}^\frac{1}{2}=n(\sprod{\cdot}{\cdot}\E{\log_\otimes Y_{n,1}\otimes \log_\otimes Y_{n,1}})^\frac{1}{2}=\sqrt{n}(\sprod{\cdot}{\cdot}((\pi^w_rE_1)^{\otimes 2} \Delta P_r))^\frac{1}{2}
\end{equation}

and

\begin{equation}
    \E{|\eta(Y_{n,1})-1|^2}^\frac{1}{2}\leq \E{\mathbbm{1}_{U^c}(Y_{n,1})}^\frac{1}{2}=O(n^{-\frac{p}{2r}})
\end{equation}

we can, after choosing $p\geq 1$ such that $\frac{1}{2}-\frac{p}{2r}<-1$, conclude that 

\begin{equation}
     \E{\eta(Y_{n,1})\log_\otimes Y_{n,1}}=\frac{1}{n}\pi_r^wE_1P_r+o(\frac{1}{n})
\end{equation}

\vs

Now on to the second moment estimate. We continue with the scalar product on  $L^{(r),w}(V)\otimes L^{(r),w}(V)$ induced by the previously chosen on $L^{(r),w}(V)$, which will be denoted still by $\sprod{\cdot}{\cdot}$. More precisely: $\sprod{a\otimes b}{c\otimes d}=\sprod{a}{c}\sprod{b}{d}$. Therefore, proceeding as before:

\begin{equation}
     \norm{n\E{(\eta(Y_{n,1})-1)\log_\otimes Y_{n,1}\otimes\log_\otimes Y_{n,1}}}\leq n\E{\norm{\log_\otimes Y_{n,1}\otimes\log_\otimes Y_{n,1}}^2}^\frac{1}{2}\E{|\eta(Y_{n,1})-1|^2}^\frac{1}{2}
\end{equation}

\vs

Looking more carefully at the first term gives

\begin{equation}
     n\E{\norm{\log_\otimes Y_{n,1}\otimes\log_\otimes Y_{n,1}}^2}^\frac{1}{2}=n(\sprod{\cdot}{\cdot}\E{(\log_\otimes Y_{n,1}\otimes\log_\otimes Y_{n,1})^{\otimes 2})}^\frac{1}{2}=n(\sprod{\cdot}{\cdot}\E{\log_\otimes Y_{n,1}^{\otimes4}})^\frac{1}{2}
\end{equation}

\vs

As with the computations from the previous moments, we will use the convolution machinery from Lemma \ref{Grouplike moments from expectation} to deduce:

\begin{equation}
    \E{\log_\otimes Y_{n,1}^{\otimes4}}=(\delta^w_{n^{-\frac{1}{r}}}\pi_r^w)^{\otimes 4}E_1^{\otimes 4}\Delta^{(4)} \exp_\otimes A=\frac{1}{n}(\pi_r^wE_1)^{\otimes 4}\Delta^{(4)}P_r
\end{equation}

\vs

Following the same steps as before, we get $\E{(\eta(Y_{n,1})-1)\log_\otimes Y_{n,1}\otimes\log_\otimes Y_{n,1}}=o(\frac{1}{n})$, hence

\begin{equation}
    \E{\eta(Y_{n,1})\log_\otimes Y_{n,1}\otimes\log_\otimes Y_{n,1}}=\frac{1}{n}(\pi_r^wE_1)^{\otimes 2}\Delta^{(2)}P_r+o(\frac{1}{n})
\end{equation}

\vs

At this point the Central Limit Theorem of Wehn can be applied to conclude that there exists a random variable $Y$ that is the weak limit of $S_n$. Furthermore, $Y$ is the distribution of a diffusion at time $1$, which implies, as $\log_\otimes\E{Y}=P_r$, that $P_r\in L(V)+L(V)L(V)$.
\end{proof}

\vs

\begin{corollary}\label{Central Limit Theorem for Signatures}
     Let $(X_n)_{n\in\N}$ a sequence of identically distributed independent random variables on $G(V)$ and $\E{X_0}=\exp_\otimes{A}\in E(V)$. Let $P_{n_0}$ be the lowest-order (possibly weighted) homogeneous component of the tensor series $A$ and let it be of order $n_0$. Let $Y_n=\delta_{(n)^{-\frac{1}{n_0}}}\prod_{j=1}^n X_j$. Then $Y_n$ converges in law to the signature of a (possibly degenerate) Brownian motion diffused on $L(V)$. 
\end{corollary}
\begin{proof}
    The only thing to prove is that, for some geometric Brownian motion $B$ diffused on the Lie polynomials, $\log_\otimes\E{Y_n}\longrightarrow P_{n_0}=\E{Sig B_1}$ implies that $Y_n$ converges weakly to $Sig B_1$. This is the object of a generalisation of   Lévy's continuity theorem for grouplike elements of the tensor series algebra due \cite[Theorem 6.31]{IlyaLyons}, which implies that, for sequences of random variables on the grouplike elements with expectations on $E(V)$, convergence of the expectations in $E(V)$ implies weak convergence of the random variables.  
\end{proof}

\vs

We can combine this endeavour with the techniques from Theorem \ref{Marcinkiewicz Supersymmetric} to prove Theorem \ref{thm:CLT_method}, which we restate here:

\begin{theorem}\label{Quotient-CLT Marcinkiewicz}
    Let $A\in T(V)$ be such that there exists a grouplike-valued random variable $X$ satisfying $\log_\otimes\E{X}=A$. Let $e_1\dots, e_d$ be a basis of $V$, $w\in (\N^*)^d$ be a weighting, $r\in \N$. Suppose that there exists a surjective graded Lie algebra map $
    \pi:L^{(r),w}(V)\longrightarrow \mathcal{L}$, where $\mathcal{L}$ is a graded finite-dimensional Lie algebra, such that each weighted dilation $\delta_\lambda^w$ induces a degree-preserving map $\tilde\delta^w_\lambda:\mathcal{L}\longrightarrow \mathcal{L}$. Let $P_r$ be the nonzero homogeneous component of $\mf{U}\pi A$ of the lowest degree with weight $w$ (in the sense that $\delta_\lambda^wP_r=\lambda^rP_r$).

    \vs
    
    Then it holds that $P_r\in \mathcal{L}+\mathcal{L}\mathcal{L}$. Furthermore, the quadratic component of $P_r$ is positive-semidefinite. 
\end{theorem}
\begin{proof}
    In primis we notice that $\pi|_{G^{(r),w}(V)}$ is a morphism of Lie groups, as from the continuity of $\pi$ follows that $\tt{Ker}\pi|_{G^{(r),w}(V)}$ is a closed subgroup of $G^{(r),w}(V)$, therefore its image with the quotient topology has a unique compatible smooth structure to become a Lie group (for example \cite{HilgertNeeb} is a good reference for the basic properties of quotients of Lie groups).

    \vs
    
   Let $\tilde{\pi}:T((V))\longrightarrow T^{(r),w}(V)$ be the projection factoring through $\mf{U}\pi_r^w$. Then 

   \begin{equation}
       \E{\tilde{\pi}X}=\exp_\otimes(\tilde{\pi} P_r)=1+\tilde{\pi} P_r
   \end{equation}

   and

   \begin{equation}
       \E{\tilde{\delta}^w_\lambda\tilde{\pi} X}=\E{\tilde{\pi}\delta^w_\lambda X}=\exp_\otimes(\tilde{\pi} \delta_\lambda^wP_r)=1+\lambda^r\tilde{\pi} P_r
   \end{equation}

   We notice also that $\tilde\pi X$ is a random variable on the Lie group of grouplike elements of $T^{(r),w}(V)$, and the proof of Theorem \ref{CLT Marcinkiewicz} proceeds mutatis mutandis.
\end{proof}

\vs

\begin{remark}
    Theorem \ref{Quotient-CLT Marcinkiewicz} is slightly more general than Theorem \ref{CLT Marcinkiewicz}, which it implies. This can be made apparent by simply taking the projection $\pi$ as $\pi^w_r$.
\end{remark}

\vs

\section{Examples}\label{Examples}

This section is devoted to provide examples of the application of the three methods that we have introduced (which we will abbreviate to PBW, WS and CLT). We will give examples of $A\in T(V)$ which fall under the scope of Theorem \ref{Marcinkiewicz Supersymmetric}, Theorem \ref{Quotient-CLT Marcinkiewicz} or Theorem \ref{thm:weighted-spectral-obstruction} insofar as the question of the impossibility of the existence of some $G(V)$-valued random variable $X$ with $\log_\otimes\E{X}=A$ is posed. These methods provide easy-to-apply criteria, as for any given $A$ the question can be settled also by Theorem \ref{Combinatorical Theorem}, that is by translating it as if it were the cumulant of some $\log_\otimes X$ and exploring what can be done. This last approach, which for now has given us the necessity of the second Eulerian idempotent $E_2$ not vanishing on $A\notin L(V)$, will be more deeply studied in a future work.

\vs

\begin{enumerate}

    \item With the PBW method (Theorem \ref{Marcinkiewicz Supersymmetric}) tensors $A\in T(V)$ can be excluded when some independence exists at the level of the generators that compose $A$ (relations of the higher Eulerian idempotents or, in a basis, Lyndon words):

    \begin{example}
        \begin{enumerate}
            \item\label{polynomial sum example} $A=p(L)$, where $p$ is a polynomial and $L$ is a Lie polynomial implies $\deg\varpi\leq 2$. More generally, we can exclude

            $$\sum_{k=1}^np_k(L_k)$$

            where the $L_k$'s freely generate a Lie subalgebra, the $p_k$'s are polynomials and at least one of the $p_k$'s has polynomial degree $>2$.

\vs

            \item\label{example PBW large} From the corollary we can exclude many curiosities, such as:

            $$A=e_1e_3-e_1^2e_2^2-e_2e_3e_4^2+[e_1,e_3]^2e_4^9$$

            \vs
            
            \item\label{example PBW Heisenberg} Another useful example of exclusion is

            $$A=e_1^2-e_1^2[e_1,e_2]^2$$

            this example can be understood by projecting $L(V)$ onto $L^{(2)}(V)$, making $e_1$ and $[e_1,e_2]$ commute. 

            \vs
            
            \item\label{example PBW less than Heisenberg} Being more conservative in the projection and using $\pi:L(V)\longrightarrow L(V)/([e_1,[e_1,e_2]],[[e_1,e_2],[e_2,[e_1,e_2]]])$ handles the case

            $$A=[e_1,[e_1,e_2]]^2-[e_1,e_2]^2[e_2,[e_1,e_2]]^2$$

            as $\pi(A)=[e_1,e_2]^2[e_2,[e_1,e_2]]^2$ and $[[e_1,e_2],[e_2,[e_1,e_2]]]=0$ and the PBW degree thereof is $4>2$.

\vs

            \item\label{example PBW-CLT} In the case of $A=[e_1,[e_1,e_2]]^2-e_1^2[e_1,e_2]^2$ both the PBW and the CLT method can be applied. Truly, $A$ can be seen not to arise as the cumulant of a $G(V)$-valued random variable through the PBW, for example, by quotienting to the Heisenberg Lie algebra $L(V)\longrightarrow L^{(2)}(V)$, while the CLT method can be applied through Theorem \ref{CLT Marcinkiewicz} because $A$ is homogeneous.
        \end{enumerate}
    \end{example}

    \vs

    \item The CLT (Theorem \ref{CLT Marcinkiewicz} and, a bit more generally, Theorem \ref{Quotient-CLT Marcinkiewicz}) imposes conditions on the lowest order (weighted) tensor-homogeneous component: setting $A_r$ to be the lowest-order (weighted) tensor homogeneous component of $A$ (of tensor degree $r$), we have $\deg_{PBW} A\leq 2$.

    \begin{example}
       \begin{enumerate}
           \item \label{example CLT homogeneous} $A=e_1e_2[e_1,e_2]^2+[e_1,[e_1,e_2]]^2$ cannot happen, as it is homogeneous but not in $L(V)+L(V)L(V)$.

\vs

           \item $A=L^q$, $q>2$ and $L$ a Lie polynomial cannot happen. Truly, let $L_s$ be the lowest order tensor homogeneous component of $L$. Then $A_r=L^{qs}$ and $qs\geq q>2$, which contradicts the CLT.

           \vs
           
            \item\label{example CLT quotient} Also

            $$A=[e_1,[e_1,e_2]]^2+e_1^4[e_1,e_2]^2$$

            can be seen to be inadmissible as a cumulant by quotienting out $[e_1,[e_1,e_2]]$ and using Theorem \ref{Quotient-CLT Marcinkiewicz} on the tensor homogeneous term $e_1^4[e_1,e_2]^2$.

\vs

            \item\label{example CLT weight} For an example where weighting matters, letting $e_1$ be of weight $1$ and $e_2$ of weight $3$ also such cases can be excluded:

            $$A=e_2^2+e_1^2[e_1,e_2]$$

\vs

            \item\label{example CLT-WS} Another example with weighting, namely weigth $3$ on $e_1$ and $1$ on $e_1$, that can be solved by this method is

            $$A=e_1^2+e_1e_2^2-[e_1,e_2]^4$$

            This example can be solved also by the weighted-spectral (WS) method by noticing that the leading term in tensor degree is $[e_1,e_2]^4$, which permits using Theorem \ref{thm:weighted-spectral-obstruction}.
       \end{enumerate} 
    \end{example}

\vs

    \item The weighted spectral method (WS method), which derives from Theorem \ref{thm:weighted-spectral-obstruction}, imposes instead conditions on the highest order weighted homogeneous component of $A$ in the tensor grading, provided this component is of the form $cL^k$ for some (weighted homogeneous) Lie polynomial $L$ and $c\in \R^*$.

    \begin{example}
       \begin{enumerate}
           \item\label{example WS e_1^2+e_2^2+[e_1,e_2]^4}  $A=e_1^2+e_2^2-[e_1,e_2]^4$ enters squarely in the conditions of the theorem, but cannot be solved by the CLT method (because of the $e_1^2+e_2^2$), nor by the PBW method (because $e_1$ and $e_2$ cannot be made to commute).

\vs

           \item\label{example WS e_1^2+e_2^2+[e_1,[e_1,e_2]]^3} A similar analysis as above can be applied to $A=e_1^2+e_2^2+[e_1,[e_1,e_2]]^3$.

\vs
           
            \item\label{example WS e_1^2+e_2^2+e_1^2[e_1,e_2]^2+[e_1,e_2]^3} The next example makes use of the liberty provided by the weighting:

            $$A=e_1^2+e_2^2-e_1^2[e_1,e_2]^2+[e_1,e_2]^3$$

            While without weights $e_1^2[e_1,e_2]^2+[e_1,e_2]^3$ dominates and is not of the form where the theorem can be used, by letting $e_1$ have weight $1$ and $e_2$ have weight $2$ now $[e_1,e_2]^3$ alone is the leading term, and the theorem applies.

\vs

            \item\label{example WS-PBW} Now $A=e_1^2-e_1^2[e_1,e_2]^2-[e_1,e_2]^4$ can be safely excluded by both the WS and the PBW methods, as tensor-homogeneous the leading term has become $[e_1,e_2]^4$, thus applying the WS method, and by projecting $\pi:L(V)\longrightarrow L^{(2)}(V)$ the PBW method can be applied because of the commutation $[\pi(e_1),\pi([e_1,e_2])]=0$.

\vs

            \item\label{example WS-CLT-PBW} Also by assigning to $e_2$ weight $3$ and to $e_1$ weight $1$ the WS method can exclude cumulants of the form $A=e_1^2-e_1^2[e_1,e_2]^2-e_2^4$ because in this way $-e_2^4$ becomes the leading term. On the other hand, the PBW method stemming from Theorem \ref{Marcinkiewicz Supersymmetric} can be applied by simply projecting $\pi:L(V)\longrightarrow S(V)$, as $\pi(A)=e_1^2-e_2^4$. Furthermore, the CLT can be applied by weighting $e_1$ $3$ times more than $e_2$, making the lowest-order weighted-tensor homogeneous term $e_2^4$ and using Theorem \ref{CLT Marcinkiewicz}.
       \end{enumerate} 
    \end{example}

    \vs

    \item\label{example unknown} The following example is outside the scope of the three methods outlined above:
    
            $$A=e_1^2-e_2^2[e_1,e_2]^2$$

            Verily so, the PBW method cannot be applied through Theorem \ref{Marcinkiewicz Supersymmetric}, as $e_1$ and $e_2$ cannot be made to commute without making the highest order term vanish. The CLT method (that refers to Theorem \ref{CLT Marcinkiewicz}) cannot be used, as, with any choice of weights, the lowest order tensor-homogeneous component of $A$ remains $e_1^2\in L(V)L(V)$, and $e_1$ cannot be quotiented out without compromising the quartic term in PBW grading. At last, for the WS method, Theorem \ref{thm:weighted-spectral-obstruction} cannot be applied, for the highest order weighted-tensor homogeneous term (independently from the choice of weights) is not of the correct form for the application of the theorem. 
\end{enumerate}

\vs

\begin{center}
\resizebox{\textwidth}{!}{%
\begin{tikzpicture}[scale=1.9, every node/.style={align=center, inner sep=2pt}]

    \draw[thick] (-3.5,0.8) circle (3.6cm);
    \draw[thick] (0.5,0.8)  circle (3.6cm);
    \draw[thick] (-1,-2.4)  circle (3.6cm);
   
   \draw[thick] (-7.2,-6.9) -- (-7.5,-6.9) -- (-7.5,5.6) -- (4.5,5.6) -- (4.5,-6.9) -- (-4.8,-6.9);
    \node at (-1.5,5.1) {\large{$A\in T(V)\wedge \nexists X\in G(V):\log_\otimes\E{X}=A$}};

    \node at (-5.3,3.3) {\large $WS$};
    \node at (2.3,3.3)  {\large $CLT$};
    \node at (-1,-5.3)  {\large $PBW$};

    \node at (-4.6,2.5)  {(\ref{example WS e_1^2+e_2^2+e_1^2[e_1,e_2]^2+[e_1,e_2]^3}) $e_1^2+e_2^2-e_1^2[e_1,e_2]^2+[e_1,e_2]^3$};
    \node at (-5.3,1.55) {(\ref{example WS e_1^2+e_2^2+[e_1,e_2]^4}) $e_1^2+e_2^2-[e_1,e_2]^4$};
    \node at (-4.9,0.7)  {(\ref{example WS e_1^2+e_2^2+[e_1,[e_1,e_2]]^3}) $e_1^2+e_2^2+[e_1,[e_1,e_2]]^3$};

    \node at (1.7,2.5)   {(\ref{example CLT homogeneous}) $[e_1,[e_1,e_2]]^2+e_1e_2[e_1,e_2]^2$};
    \node at (2.2,1.6)   {(\ref{example CLT quotient}) $[e_1,[e_1,e_2]]^2+e_1^4[e_1,e_2]^2$};
    \node at (2.4,0.75)  {(\ref{example CLT weight}) $e_2^2+e_1^2[e_1,e_2]$};

    \node at (-2.9,-3.3) {(\ref{example PBW Heisenberg}) $e_1^2-e_1^2[e_1,e_2]^2$};
    \node at (0.5,-3.55) {(\ref{example PBW less than Heisenberg}) $[e_1,[e_1,e_2]]^2-[e_1,e_2]^2[e_2,[e_1,e_2]]^2$};
    \node at (-1.4,-4.4) {(\ref{example PBW large}) $e_1e_3-e_1^2e_2^2-e_2e_3e_4^2+[e_1,e_3]^2e_4^9$};

    \node at (-1.4,1.8)   {(\ref{example CLT-WS}) $e_1^2+e_1e_2^2-[e_1,e_2]^4$};
    \node at (-3.3,-2.0)  {(\ref{example WS-PBW}) $e_1^2-e_1^2[e_1,e_2]^2-[e_1,e_2]^4$};
    \node at (0.9,-1.75)  {(\ref{example PBW-CLT}) $[e_1,[e_1,e_2]]^2-e_1^2[e_1,e_2]^2$};

    \node at (-1.5,0) {$[e_1,e_2]^{k\geq 3}$\\ \\ \\(\ref{example WS-CLT-PBW}) $e_1^2-e_1^2[e_1,e_2]^2-e_2^4$};

    \draw[thick] (-6,-6.9) circle (1.2cm);
    \node at (-6,-7) {(\ref{example unknown}) $e_1^2-e_2^2[e_1,e_2]^2$};
\end{tikzpicture}%
}
\end{center}

The above Venn diagram showcases a number of tensor polynomial that can provably (via weighted spectral, central limit theorem, Poincar\'e-Birkhoff-Witt method, respectively) not arise as signature cumulants, supported our conjecture that  polynomial signature cumulants must have PBW degree less equal two.

\vs

\section*{Useful Notation}
\addcontentsline{toc}{section}{Useful Notation}
Let $V$ be a vector space:
\begin{enumerate}
    \item $T(V)$ is the tensor algebra of $V$;
    \item $T((V))$ is the tensor series algebra of $V$;
    \item  $E(V)$ is the completion of $T(V)$, which can be embedded into $T((V))$;
    \item $S(V)$ is the symmetric tensor algebra of $V$;
    \item $S((V))$ is the symmetric tensor series algebra of $V$;
    \item $G(V)$ denotes the grouplike elements of $T((V))$;
    \item $L(V)$ denotes the free Lie algebra over $V$ (or, equivalently, the primitive elements of $T(V)$);
    \item $L((V))$ denotes the Lie series over $V$ (the primitive elements of $T((V))$);
    \item The concatenation product on $T(V)$ will be denoted by $\otimes$ (as a bilinear function, as an operation we just concatenate as $\otimes(a,b)=ab$) and the concatenation product on $S(V)$ by $\odot$. Unless otherwise specified, for $a\in A $ and $b\in B$ (with the possibility of $A=B$) $a\otimes b$ will denote the corresponding element in $A\otimes B$.  
\end{enumerate}

\vs

Let $(H,\nabla,\Delta,\eta,\varepsilon,S)$ (set, product, coproduct, unit, counit, antipode) be a Hopf algebra:
\begin{enumerate}
    \item $\mf{G}H$ is the group of grouplike elements of $H$;
    \item $\mf{P}H$ is the Lie algebra of primitive elements of $H$;
    \item $H_0$ is the kernel of the counit;
    \item $H_1$ is the set of elements $h$ such that $\varepsilon(h)=1$.
\end{enumerate}

\vs

Let $X$ be a metric space:

\begin{enumerate}
    \item $B_X(x,R)$ is the open ball of radius $R$ centered in $x$;
    \item $B_X[x,R]$ is the closed ball of radius $R$ centered in $x$.
\end{enumerate}

\vs

Let $M$ be a smooth manifold, then both $\mathcal{D}(M)$ and $\mathcal{C}_c^\infty(M)$ denote the test functions (smooth compactly-supported functions) on $M$.

\vs

In the context of partial differential operators, $D=-i\nabla$.

\vs

In the context of a Lie bracket, we denote by $[XYZ...W]$ the bracket $[_{...}[X,Y],Z],...],W]$.

\vs
\vs

\vs

\addcontentsline{toc}{section}{Bibliography}

\printbibliography

\end{document}